\documentclass[12pt,reqno]{amsart}
\usepackage[T1]{fontenc}
\usepackage[utf8]{inputenc}
\usepackage{lmodern}
\usepackage[hmargin=28mm,vmargin=29mm]{geometry}
\usepackage{amsmath,amssymb,amsthm,mathtools,mathrsfs}
\usepackage{enumitem,needspace}
\usepackage[expansion=false]{microtype}
\usepackage{dsfont,cite}
\usepackage[bookmarksnumbered,colorlinks,linkcolor=blue,
  anchorcolor=blue,citecolor=blue,urlcolor=blue,
  plainpages]{hyperref}

\numberwithin{equation}{section}
\newtheorem{theorem}{Theorem}[section]
\newtheorem{proposition}[theorem]{Proposition}
\newtheorem{lemma}[theorem]{Lemma}
\newtheorem{corollary}[theorem]{Corollary}
\theoremstyle{definition}

\theoremstyle{remark}

\theoremstyle{plain}
\allowdisplaybreaks

\title[Matrix-weighted square functions]{Matrix-weighted square functions on spaces of homogeneous type}

\author[C. Pang]{Changbao Pang}
\address{School of Mathematical Sciences, Shanxi Normal University, Taiyuan 030031, China}
\email{cbpangmath@sxnu.edu.cn}

\author[Y. Wang]{Yanjiao Wang}
\address{School of Mathematical Sciences, Shanxi Normal University, Taiyuan 030031, China}
\email{226109022@sxnu.edu.cn}

\date{December 31, 2026}
\subjclass[2020]{Primary 42B25; Secondary 42B20, 32A35}
\keywords{Matrix weights, Littlewood--Paley functions, Lusin area integrals, sparse domination}

\thanks{This work was supported by the National Natural Science Foundation of China (Grant No. 12301153).}

\theoremstyle{definition}
\newtheorem{example}[theorem]{Example}
\theoremstyle{plain}
\providecommand{\supp}{\operatorname{supp}}

\hypersetup{bookmarksdepth=3}
\begin{document}

\begin{abstract}
We prove sharp matrix $A_p$ bounds for vertical square functions and Lusin area integrals on doubling metric measure spaces. Under an unweighted quadratic estimate and standard size and H\"older bounds on the kernels, the optimal exponent is $1/(p-1)$ for $1<p\leq 2$ and $1/2+1/[p(p-1)]$ for $2<p<\infty$. We also establish reverse inequalities for both square functions modulo the common null space of the underlying operators, assuming a reproducing formula and upper bounds on the weighted space and its dual. Our main tools are simultaneous sparse domination of all scalar projections, a weighted embedding estimate, a dyadic construction for sharpness and a duality argument based on a reproducing formula.
\end{abstract}
\maketitle
\setcounter{tocdepth}{1}
\tableofcontents

\section{Introduction}\label{sec:intro}

We are concerned with the dependence of the best constants in two square function inequalities on the characteristic of a matrix weight. Recall how the two integrals arise in the study of boundary values of analytic functions in the disc. To each point of the circle one associates a radius in the case of the Littlewood--Paley square function and a region with vertex at that point in the case of the Lusin area integral. These are the respective domains of integration. See Littlewood and Paley \cite{LP1931}, Marcinkiewicz and Zygmund \cite{MZ1938} and Stein \cite{S1970}. For the early weighted theory we refer to Segovia and Wheeden \cite{SW1973}, Gundy and Wheeden \cite{GW1974} and Muckenhoupt and Wheeden \cite{MW1974}.

For a scalar $A_p$ weight $w$, the least power of $[w]_{A_p}$ in the classical square function estimates is
$$
 \max\big\{1/2,1/(p-1)\big\},\quad 1<p<\infty.
$$
Hukovic, Treil and Volberg \cite{HTV2000} proved linear dependence for the dyadic square function when $p=2$. Subsequently, using the intrinsic square function of Wilson \cite{W2007}, Lerner \cite{L2011} was able to determine the best power of $[w]_{A_p}$ for general $p$. See Lerner \cite{L2014} for the sharp dependence on aperture. In the setting of spaces of homogeneous type we refer to the work of Bui and Duong \cite{BD2020}.

One may ask whether this scalar estimate persists for matrix weights with the same power of the characteristic. We shall prove that it fails for each $p>2$. For this purpose the usual Haar differences on the unit interval and weights of order two suffice.

Throughout, $(X,d)$ is a metric space with a Borel measure $\mu$. We use the notation $B(x,r)=\{y\in X:d(x,y)<r\}$ and $V(x,r)=\mu(B(x,r))$ and make the doubling assumption
$$
 0<V(x,2r)\leq C_\mu V(x,r)<\infty,\quad \forall x\in X,\ r>0.
$$
The two averages we shall need on a measurable set $E$ of measure $0<\mu(E)<\infty$ are
$$
 \langle h\rangle_E=\frac{1}{\mu(E)}\int_E h d\mu,\quad
 \langle h\rangle_{s,E}=\langle |h|^s\rangle_E^{1/s},\quad 1\leq s<\infty.
$$
If necessary we indicate the variable, writing $\langle h(x)\rangle_{x\in E}$. We choose the inner product to be linear in the first variable, i.e., $\langle u,v\rangle=\sum_{j=1}^m u_j\overline{v_j}$ in $\mathbb C^m$. The corresponding vector and operator norms are denoted by $|\cdot|$ and $\|\cdot\|$, respectively. We abbreviate the norm in $L^p(X)$ to $\|\cdot\|_p$.

Let $1<p<\infty$ and $p'=p/(p-1)$. A matrix weight is a measurable $m\times m$ matrix function $W$ which is Hermitian and positive definite almost everywhere. We define powers of $W$ pointwise by the spectral calculus. Let $Y=L^p(X,W;\mathbb C^m)$ denote the space of all measurable functions $f$ with values in $\mathbb C^m$ such that
$$
 \|f\|_Y=\|f\|_{p,W}=\Big(\int_X |W^{1/p}(x)f(x)|^p d\mu(x)\Big)^{1/p}<\infty.
$$
Following Nazarov and Treil \cite{NT1997} and Volberg \cite{V1997}, we say that $W\in A_p(X;\mathbb C^m)$ if
\begin{equation}\label{mw:ap}
 [W]_{A_p}=\sup_B
 \Big\langle\Big\langle\|W^{1/p}(x)W^{-1/p}(y)\|^{p'}\Big\rangle_{y\in B}^{p/p'}
 \Big\rangle_{x\in B}<\infty,
\end{equation}
where the supremum is taken over all balls in $X$. For $m=1$, the characteristic in \eqref{mw:ap} reduces to $\sup_B\langle W\rangle_B\langle W^{-1/(p-1)}\rangle_B^{p-1}$, as in Muckenhoupt's definition \cite{M1972}.

The matrix $A_2$ condition characterizes the weights for which the Hilbert transform is bounded, by a theorem of Treil and Volberg \cite{TV1997-1,TV1997-2}. The Hilbert transform and the dyadic square function differ in their dependence on the characteristic. Domelevo, Petermichl, Treil and Volberg \cite{DPTV2026} disproved the linear bound for the Hilbert transform. For the dyadic square function, building on the work of Bickel, Petermichl and Wick \cite{BPW2016}, Hyt\"onen, Petermichl and Volberg \cite{HPV2019} proved the sharp linear bound. Treil \cite{T2023} treated nonhomogeneous filtrations.

For $1<p<\infty$, Isralowitz \cite{I2020} proved an upper bound for the dyadic square function with exponent
\begin{equation}\label{e:beta}
 \beta(p)=\frac1{p-1}+\Big(\frac12-\frac1p\Big)_+
 =\begin{cases}
  1/(p-1),&1<p\leq2,\\
  1/2+1/[p(p-1)],&2<p<\infty,
 \end{cases}
\end{equation}
which he showed to be optimal for $1<p\leq2$. Here $u_+=\max\{u,0\}$. Hyt\"onen, Yang, Yuan and Zhang \cite{HYYZ2026} obtained quantitative bounds for local Haar square functions. For general filtrations, Chen, Jiao, Quan and Wu \cite[Theorem B]{CJQW2027} proved a martingale square function inequality with the same exponent $\beta(p)$. They asked whether this exponent is optimal for $p>2$.

Let $Q=(Q_t)$ be a family of linear operators mapping scalar functions to functions with values in a separable complex Hilbert space $H$. On $\mathbb C^m$-valued functions we let $Q_t$ act coordinatewise. The resulting functions take values in $H^m$, where $\|u\|_{H^m}^2=\sum_{j=1}^m\|u_j\|_H^2$. Each $m\times m$ matrix $M$ acts on $H^m$ as $M\otimes I_H$. We assume that the kernels and integrands are jointly measurable. In the scale variable we use either $d\nu(t)=dt/t$ on $(0,\infty)$ or counting measure on $\{2^{-j}:j\in\mathbb Z\}$.

Following the terminology of Auscher, Hofmann and Martell \cite{AHM2012}, we define the vertical square function by
\begin{equation}\label{eq:vertical}
 G_{Q,W}f(x)^2=\int\|W^{1/p}(x)Q_tf(x)\|_{H^m}^2 d\nu(t).
\end{equation}
For an aperture $a>0$ the conical square function is defined by
\begin{equation}\label{eq:conical}
 S^a_{Q,W}f(x)^2=\int\int_{B(x,at)}
 \|W^{1/p}(x)Q_tf(y)\|_{H^m}^2\frac{d\mu(y)}{V(y,at)}d\nu(t).
\end{equation}
In \eqref{eq:conical} the weight is taken at the vertex $x$. The normalization, on the other hand, is determined by the point $(y,t)$ at which we integrate. The vertices for which this point belongs to the cone form the ball $B(y,at)$, which accounts for the normalizing factor in the denominator of \eqref{eq:conical}. For related characterizations of matrix-weighted function spaces see Frazier and Roudenko \cite{FR2021} and Wang, Yang and Zhang \cite{WYZ2024}.

On spaces of homogeneous type, Han, M\"uller and Yang \cite{HMY2006} characterized scalar atomic Hardy spaces by area integrals using a reproducing formula and a lower bound on the measure of balls. He, Han, Li, Liu, Yang and Yuan \cite{HHLLYY2019} obtained Littlewood--Paley characterizations of the Hardy spaces of Coifman and Weiss in the range determined by wavelet regularity. For Triebel--Lizorkin spaces, He, Wang, Yang and Yuan \cite{HWYY2021} obtained such characterizations by means of wavelet and molecular decompositions.

What is the least power of $[W]_{A_p}$ one can use for the two square functions? The first theorem answers this question. The only unweighted inequality we require is the quadratic estimate
\begin{equation}\label{eq:energy}
 \int\|Q_th\|_{L^2(X;H)}^2d\nu(t)\leq C_2^2\|h\|_2^2,\quad \forall h\in L^2(X).
\end{equation}
On bounded functions $h$ of bounded support, let $Q_th(u)=\int_X q_t(u,v)h(v)d\mu(v)$. For brevity we write $D_t(u,v)=t+d(u,v)$ and set, for $\epsilon>0$,
$$
 \kappa_t(u,v)=\frac1{V(u,D_t(u,v))}
 \Big(\frac t{D_t(u,v)}\Big)^\epsilon.
$$
By $U\lesssim V$ we mean that $U\leq CV$ for some $C$ not depending on the variables in question. If the reverse estimate holds as well, we write $U\asymp V$, that is, we have in addition $V\lesssim U$.

\begin{theorem}\label{thm:scale}
Let $Q$ be given by the integral representation above and suppose that \eqref{eq:energy} holds. Assume that for some $\epsilon>0$ and $0<\delta\leq1$ we have
\begin{equation}\label{eq:qsize}
 \|q_t(u,v)\|_H\lesssim\kappa_t(u,v)
\end{equation}
and, whenever $d(u,u')\leq D_t(u,v)/2$,
\begin{equation}\label{eq:qsmooth}
 \begin{split}
 &\|q_t(u,v)-q_t(u',v)\|_H+\|q_t(v,u)-q_t(v,u')\|_H\\
 &\quad\lesssim\kappa_t(u,v)
 \Big(\frac{d(u,u')}{D_t(u,v)}\Big)^\delta.
 \end{split}
\end{equation}
Then for all $1<p<\infty$, $W\in A_p(X;\mathbb C^m)$ and $a>0$,
\begin{equation}\label{eq:upper}
 \|G_{Q,W}f\|_p+\|S^a_{Q,W}f\|_p
 \lesssim [W]_{A_p}^{\beta(p)}\|f\|_{p,W},\quad \forall f\in Y.
\end{equation}
The constant depends only on $p,m,a,C_\mu,C_2,\epsilon,\delta$ and the constants occurring in \eqref{eq:qsize} and \eqref{eq:qsmooth}. In the case of $S^a_{Q,W}$, the estimate in \eqref{eq:qsmooth} may be restricted to the second term on the left.

For both choices of scale measure, the exponent is optimal for each square function, even for $2\times2$ weights on a fixed doubling ultrametric probability space.
\end{theorem}

Let us explain why \eqref{e:beta} is necessary for $p>2$ in the martingale problem. Take the Haar differences on the unit interval with the dyadic distance. For this distance a ball is just a dyadic interval and conversely. We are therefore dealing with the dyadic characteristic and, up to normalization, with the dyadic square function in the vertical estimate. Our example proves the sharpness of \cite[Theorem B]{CJQW2027} for the dyadic filtration, thus answering Chen, Jiao, Quan and Wu. The sharpness assertion of Theorem \ref{thm:scale} concerns uniform estimates over the class in question. The best exponent for an individual family can be smaller.

Consider now the reverse problem. What part of $f$ can one recover if the operators $Q_t$ have a nontrivial common null space? The following theorem answers this question for both square functions, assuming a reproducing formula with two possibly distinct families of operators.

Under the unweighted integral pairing the dual of $Y$ is $Y^*=L^{p'}(X,W^{-1/(p-1)};\mathbb C^m)$. By an upper estimate on $Y$ we mean a bound for the $L^p(X)$ norm of the square function by a constant times $\|f\|_{p,W}$, initially for $f\in Y\cap L^2(X;\mathbb C^m)$. We use the analogous convention on $Y^*$.

\begin{theorem}\label{thm:lower}
Suppose that $1<p<\infty$, that $W$ is a matrix weight and that $P$ is an orthogonal projection in $L^2(X)$. Let both $Q$ and $\widetilde Q$ satisfy \eqref{eq:energy}, with the same target space $H$. Suppose also that $Q_tP=0$ for $\nu$-almost all $t$ and that, for a constant $c\ne0$,
\begin{equation}\label{eq:repro}
 \int\langle Q_tf,\widetilde Q_th\rangle_{L^2(X;H)}d\nu(t)
 =c\langle(I-P)f,h\rangle_{L^2(X)},\quad \forall f,h\in L^2(X).
\end{equation}
Fix either $\mathcal S=G$ or $\mathcal S=S^a$ with $a>0$. Suppose that the upper estimates for $\mathcal S_{Q,W}$ and $\mathcal S_{\widetilde Q,W^{-1/(p-1)}}$ hold on $Y$ and $Y^*$, respectively. Then $P$, acting coordinatewise, extends uniquely to a bounded projection on $Y$. Moreover, for every $f\in Y$,
\begin{equation}\label{eq:two}
 \|\mathcal S_{Q,W}f\|_p\asymp\|(I-P)f\|_{p,W}
\end{equation}
and
\begin{equation}\label{eq:full}
 \|f\|_{p,W}\asymp\|Pf\|_{p,W}+\|\mathcal S_{Q,W}f\|_p.
\end{equation}
The constants in both equivalences depend only on $|c|^{-1}$ and the constants in the two upper estimates.
\end{theorem}

In particular, the boundedness of $P$ on the weighted space is a conclusion of the theorem. Theorem \ref{thm:lower} applies to any pair of upper estimates, including those in Theorem \ref{thm:scale}. The duality argument requires no kernel regularity.

The main difficulty in Theorem \ref{thm:scale} already arises in the vertical estimate. In \eqref{eq:vertical} the directions in which we project $Q_tf$ depend on $x$. In Section \ref{sec:sparse} we therefore construct a single sparse family that works simultaneously for all $f_e=\langle f,e\rangle$, $e\in\mathbb C^m$, following the convex body approach of Nazarov, Petermichl, Treil and Volberg \cite{NPTV2017}. Let $B_j$ and $s_j$ denote the balls and scales associated with a chain of stopping cubes. For a function supported in $B_0$ and for $s_{j+1}<t\leq s_j$, we use the decomposition
$$
 f_e=\mathbf1_{B_j}f_e+\sum_{i<j}\mathbf1_{B_i\setminus B_{i+1}}f_e.
$$
The contribution of the $i$-th annulus carries the factor $(s_j/s_{i+1})^\epsilon$ from the bound on the kernel. This factor decreases geometrically with the difference of the indices, which permits summation in $\ell^2$ along the chain. It is important here that the chain is independent of $e$. In the embedding that remains to be proved, each cube has its own weight in the average. We collect the descendants of the cube by generation to estimate this average.

In Section \ref{sec:weighted} we specialize to $e=W^{1/p}(x)e_j$, the $e_j$ being the coordinate vectors. The embedding then yields \eqref{eq:upper}. To treat the area integral it is enough to take a kernel with values in $L^2(X;H)$. For the example proving sharpness when $p>2$ we modify the weights of Jiao, Quan, Wu and Xie \cite{JQWX2026}. Our test function has the same coordinate vector as normalized Haar coefficient on all intervals on which we proceed with the construction. This permits an explicit computation of the sum of squares.

In the proof of Theorem \ref{thm:lower}, the identity $\langle W^{1/p}(x)u,W^{-1/p}(x)v\rangle=\langle u,v\rangle$ cancels the two matrix factors in the pairing. For the area integral, integration over the vertices also cancels the denominator in \eqref{eq:conical}. In Section \ref{sec:lower} we use this argument to extend $I-P$ to a bounded operator on $Y$ and derive a corollary for spectral multipliers. In Section \ref{ex:section} we apply both theorems to Euclidean square functions, the Littlewood--Paley $g^*_\lambda$-function and area integrals on the complex unit ball.

\

\section{Preliminaries and sparse estimates}\label{sec:sparse}

Let us indicate how the results of this section enter the proof of Theorem \ref{thm:scale}. Taking a coordinate of $W^{1/p}(x)Q_tf(x)$ leads to a scalar problem for a projection of $f$ in a direction which varies with $x$. The point of Proposition \ref{prop:directions} is that one may use a single sparse family for all such projections. In the averages which result, $W^{1/p}(x)$ acts on the integrand. These averages are dealt with in Proposition \ref{p:localquad}.

\subsection{Directional estimates for matrix weights}\label{mw:section}

We begin with a remark on duality which will be useful for the reverse bounds. The mapping given by multiplication by $W^{1/p}$ takes $Y$ isometrically onto $L^p(X;\mathbb C^m)$, its inverse being multiplication by $W^{-1/p}$. In view of $\big(W^{-1/(p-1)}\big)^{1/p'}=W^{-1/p}$ and the fact that $W^{1/p}$ is self-adjoint we have
$$
 \int_X\langle f,h\rangle d\mu
 =\int_X\langle W^{1/p}f,W^{-1/p}h\rangle d\mu,
 \quad \forall f\in Y,\ h\in Y^*.
$$
The usual duality of $L^p$ spaces now identifies $Y^*$, as defined in Section \ref{sec:intro}, isometrically with the dual of $Y$. This identification requires no $A_p$ condition. We denote by $\mathcal B(U,V)$ the space of bounded linear maps from $U$ into $V$, equipped with the operator norm, and write $\mathcal B(U)=\mathcal B(U,U)$.

In order to make a stopping time selection below we shall use the following elementary fact. It is closely related to the reducing matrices of Roudenko \cite{R2003,R2004}, except that we need the assertion for a seminorm.

\begin{lemma}\label{lem:basis}
For every seminorm $\rho$ on $\mathbb C^m$ there are vectors $u_1,\ldots,u_l$, $0\leq l\leq m$, normalized by $\rho(u_i)=1$, with the following property. Each $e\in\mathbb C^m$ can be written as
$$
 e=e_0+\sum_{i=1}^l c_i u_i,\quad e_0\in\ker\rho,\quad |c_i|\leq\rho(e).
$$
For $\rho$ a norm, this gives a basis $u_i$ with coefficients $c_i=\langle e,v_i\rangle$ relative to that basis, $(v_i)$ denoting the dual basis.
\end{lemma}

\begin{proof}
Put $l=\dim(\mathbb C^m/\ker\rho)$. In case $l=0$ we need only put $e_0=e$. On choosing coordinates in the quotient we may compute determinants there. Let us maximize the absolute value of the determinant of a matrix with $l$ columns, subject to the condition that each column be of norm at most one in the quotient. We are maximizing a continuous function on a compact set. Its maximum is not zero, since there is a basis consisting of vectors of norm at most one. Hence none of the columns of an extremal matrix vanishes. Dividing any column by its norm is admissible in our problem and divides the value of the determinant by the same number. It follows that each norm is one.

Let $u_i$ be any lifts of the column vectors. Decomposing the image of $e$ in this basis gives the representation in the lemma. To estimate its coefficients suppose that $\rho(e)>0$ and replace column $i$ by the image of $e/\rho(e)$ in the closed unit ball. By multilinearity the absolute value of the determinant changes by a factor of $|c_i|/\rho(e)$. This factor is at most one by our choice of the matrix. For $e\in\ker\rho$ all coefficients may be taken to be zero.
\end{proof}

Let $L$ be a measurable set of positive measure contained in some ball. We write $[W]_{A_p,L}$ for the quantity in \eqref{mw:ap} obtained by taking both averages over $L$. For a scalar weight $w$ we use the notation
$$
 [w]_{s,L}=\langle w\rangle_L\langle w^{-1/(s-1)}\rangle_L^{s-1},
 \quad 1<s<\infty.
$$
In what follows we take averages over balls or dyadic cubes. We refer to \cite{CMNPR2026} for related estimates on the scalar weights associated with individual directions.

\begin{lemma}\label{lem:directions}
If $W\in A_p(X;\mathbb C^m)$, then $\|W^{1/p}\|^p$ and $\|W^{-1/p}\|^{p'}$ are locally integrable. For every $L$ as above and all nonzero $u,v\in\mathbb C^m$, we have
\begin{equation}\label{eq:directional}
 [|W^{1/p}v|^p]_{p,L}\leq [W]_{A_p,L},\quad
 [|W^{-1/p}u|^{p'}]_{p',L}\leq [W]_{A_p,L}^{1/(p-1)}.
\end{equation}
Moreover, one can choose dual bases $(u_i)$ and $(v_i)$ for each $L$ such that
\begin{equation}\label{eq:bases}
 \langle |W^{-1/p}u_i|\rangle_{p',L}=1,\quad
 \langle |W^{1/p}v_i|\rangle_{p,L}\leq [W]_{A_p,L}^{1/p},\quad 1\leq i\leq m.
\end{equation}
The dual weight satisfies $[W^{-1/(p-1)}]_{A_{p'}}\leq m^{p'}[W]_{A_p}^{1/(p-1)}$.
\end{lemma}

\begin{proof}
To begin with, let $B$ be an arbitrary ball. For almost all $x\in B$ we have that $W^{1/p}(x)$ is invertible and that the inner mean in \eqref{mw:ap} is finite. Fixing such an $x$, we see that the inequality
$$
 \|W^{-1/p}(y)\|\leq\|W^{-1/p}(x)\|\|W^{1/p}(x)W^{-1/p}(y)\|
$$
shows that $\|W^{-1/p}\|\in L^{p'}(B)$. On the other hand, for some $M<\infty$ the set $E=\{y\in B:\|W^{1/p}(y)\|\leq M\}$ has positive measure. As $\|W^{1/p}(x)\|\leq M\|W^{1/p}(x)W^{-1/p}(y)\|$ for almost every $y\in E$, taking the inner mean and then the outer one yields
$$
 \langle\|W^{1/p}\|\rangle_{p,B}
 \leq M\Big(\frac{\mu(B)}{\mu(E)}\Big)^{1/p'} [W]_{A_p,B}^{1/p}.
$$

The two quotients
$$
 \frac{|W^{1/p}(x)v|}{|W^{1/p}(y)v|},\quad
 \frac{|W^{-1/p}(y)u|}{|W^{-1/p}(x)u|}
$$
have the common upper bound $\|W^{1/p}(x)W^{-1/p}(y)\|$, where for the second quotient we use $W^{-1/p}(y)W^{1/p}(x)=(W^{1/p}(x)W^{-1/p}(y))^*$. Form the $p'$-mean in $y$ and then the $p$-mean in $x$, with both variables ranging over $L$. The two quotients give $[|W^{1/p}v|^p]_{p,L}^{1/p}$ and $[|W^{-1/p}u|^{p'}]_{p',L}^{1/p'}$ in that order. Their common bound is now $[W]_{A_p,L}^{1/p}$, proving \eqref{eq:directional}. In particular $[W]_{A_p,L}\geq1$.

To construct the two bases, apply Lemma \ref{lem:basis} with the norm $n_L(u)=\langle |W^{-1/p}u|\rangle_{p',L}$. The bound on the coefficients shows that the dual basis satisfies
\begin{align*}
 |W^{1/p}(x)v_i|=&\sup_{|e|=1}|\langle W^{1/p}(x)e,v_i\rangle|
 \leq\sup_{|e|=1}n_L(W^{1/p}(x)e)\\
 \leq&\Big\langle\|W^{1/p}(x)W^{-1/p}(y)\|^{p'}\Big\rangle_{y\in L}^{1/p'}.
\end{align*}
Taking the $p$-mean in $x$, we obtain \eqref{eq:bases}. For the dual weight the two means occur in the reverse order. To separate the variables, we write
$$
 W^{-1/p}(y)W^{1/p}(x)=\sum_{i=1}^m(W^{-1/p}(y)u_i)(W^{1/p}(x)v_i)^*.
$$
Endow $L$ with normalized measure. The triangle inequality for the mixed norm and \eqref{eq:bases} yield
$$
 \big\|\|W^{-1/p}(y)W^{1/p}(x)\|\big\|_{L_y^{p'}(L_x^p)}
 \leq\sum_{i=1}^m\langle |W^{-1/p}u_i|\rangle_{p',L}\langle |W^{1/p}v_i|\rangle_{p,L}
 \leq m[W]_{A_p,L}^{1/p}.
$$
The asserted bound for the dual weight follows by raising this inequality to the power $p'$ and taking the supremum over all balls.
\end{proof}

\subsection{Scalar kernel estimates}\label{sec:scale}

In the scalar estimates and the selection of cubes below, we use the kernel representation in Theorem \ref{thm:scale} for bounded functions of bounded support. For a measurable set of scales $I\subseteq(0,\infty)$, let
$$
 G_Ih(x)=\Big(\int_I\|Q_th(x)\|_H^2d\nu(t)\Big)^{1/2},\quad G=G_{(0,\infty)}.
$$
For either choice of $\nu$ we have the uniform estimate
\begin{equation}\label{eq:geometric}
 \int_{t\leq s}(t/s)^{2\alpha}d\nu(t)+
 \int_{t>s}(s/t)^{2\alpha}d\nu(t)\lesssim_\alpha1,\quad \forall s,\alpha>0.
\end{equation}
For $d\nu(t)=dt/t$ the left-hand side equals $1/\alpha$. In the dyadic case each integral is bounded by the geometric sum $\sum_{j\geq0}2^{-2j\alpha}$.

We shall use the following properties of the adjacent dyadic systems of Hyt\"onen and Kairema \cite[Theorem 4.1, Lemma 4.12 and Remark 4.13]{HK2012}. In each system $\mathcal D$ the cubes of a given generation partition $X$. Cubes of different generations are distinguished even if they coincide as sets. We write $\ell(Q)=b^{g(Q)}$, where $g(Q)$ is the generation of $Q$ and $0<b<1$. If $z_Q$ and $\widehat Q$ denote the center and the parent of $Q$, respectively, then
$$
 B(z_Q,c_0\ell(Q))\subseteq Q\subseteq B(z_Q,C_0\ell(Q)),\quad
 \mu(\widehat Q)\leq D_0\mu(Q).
$$
For every ball of radius $r$ there is a cube of scale comparable to $r$ in one of the finitely many systems that contains the ball. This also holds when the ball is all of $X$. The constants depend only on the doubling constant.

For a ball $B$ we write $\lambda B$ for its concentric dilate by a factor $\lambda>0$. Doubling shows that the cube chosen above for $B$ has measure comparable to $\mu(B)$. It follows that the uncentered Hardy--Littlewood maximal function
$$
 Mh(x)=\sup_{B\ni x}\langle |h|\rangle_B
$$
is of weak type $(1,1)$, being dominated by a constant multiple of the sum of finitely many dyadic maximal functions. The dyadic averages converge to the function at each Lebesgue point $x$. In fact, given a cube containing $x$, we need only take a ball about this point large enough to contain the cube, which we can do with the measure of the ball at most a fixed multiple of that of the cube.

We next prove the weak type bound for $G$. The cancellation on each cube supplies the decay in $t$ needed at large scales. This part of the argument also applies when $\mu(X)<\infty$.

\begin{lemma}\label{lem:weak}
Suppose that \eqref{eq:energy} holds and that the second term in \eqref{eq:qsmooth} satisfies the indicated bound. Then for every bounded function $h$ of bounded support,
$$
 \mu\{x:Gh(x)>\lambda\}\lesssim\lambda^{-1}\|h\|_1,\quad \forall\lambda>0.
$$
\end{lemma}

\begin{proof}
The only case requiring proof is that in which $\mu(X)>\lambda^{-1}\|h\|_1$. Thus we may take a ball containing the support of $h$ and having measure larger than $\lambda^{-1}\|h\|_1$. Take a dyadic cube containing this ball. Its average of $|h|$ is less than $\lambda$. In this cube perform the usual decomposition by taking the maximal subcubes $J$ on which $\langle |h|\rangle_J>\lambda$. Put
$$
 b_J=(h-\langle h\rangle_J)\mathbf1_J,\quad g=h-\sum_J b_J.
$$
These cubes $J$ are pairwise disjoint. On the parent of a selected cube the condition on the average fails, so that $\langle|h|\rangle_J\leq D_0\langle|h|\rangle_{\widehat J}\leq D_0\lambda$. Off the selected cubes we have $|h|\leq\lambda$ a.e., by differentiation. We therefore have
$$
 \sum_J\mu(J)\leq\lambda^{-1}\|h\|_1,\quad
 \sum_J\|b_J\|_1\leq2\|h\|_1,\quad
 \|g\|_2^2\leq D_0\lambda\|g\|_1\leq D_0\lambda\|h\|_1.
$$
For the good part, \eqref{eq:energy} and Chebyshev's inequality give $\mu\{Gg>\lambda/2\}\leq4C_2^2D_0\lambda^{-1}\|h\|_1$.

With every selected cube we associate $J^*=B(z_J,4C_0\ell(J))$. The estimate for the sum of their measures and doubling show that $\mu(\bigcup_J J^*)\lesssim\lambda^{-1}\|h\|_1$. Suppose $x\notin J^*$ and set $R=d(x,z_J)$. We take advantage of the cancellation $\int_J b_J d\mu=0$ by subtracting the kernel at the center. The choice of the enlarged ball ensures that $d(y,z_J)\leq R/4$ throughout $J$. We may thus use the bound for the second term of \eqref{eq:qsmooth} to write
\begin{align*}
 \|Q_tb_J(x)\|_H
 \leq&\int_J\|q_t(x,y)-q_t(x,z_J)\|_H|b_J(y)|d\mu(y)\\
 \lesssim&\frac{\|b_J\|_1}{V(z_J,R)}
 \Big(\frac{\ell(J)}R\Big)^\delta
 \Big(\frac t{t+R}\Big)^\epsilon
 \Big(\frac R{t+R}\Big)^\delta.
\end{align*}
In the region $t\leq R$ the last two factors together are majorized by $(t/R)^\epsilon$ and in the region $t>R$ by $(R/t)^\delta$. From \eqref{eq:geometric} their product has a bounded $L^2(d\nu)$ norm, irrespective of $R$. We are left with an integral over the complement of the ball. Breaking it up into the annuli $2^{j+1}J^*\setminus2^jJ^*$ and using the doubling property we conclude that
$$
 \int_{X\setminus J^*}Gb_J d\mu\lesssim\|b_J\|_1\sum_{j\geq0}2^{-j\delta}.
$$

For any finite subsum, integration of its square function over the complement of $\bigcup_J J^*$ gives at most $C\|h\|_1$, by the triangle inequality. To pass to the limit, note that the functions $b_J$ have disjoint supports and $h-g\in L^2(X)$, so that we have convergence in $L^2(X)$ to $h-g$. By \eqref{eq:energy} the square functions of the partial sums tend to $G(h-g)$ in $L^2(X)$. We may pass to an almost everywhere convergent subsequence and apply Fatou's lemma. This proves the same bound for the integral of $G(h-g)$, and Chebyshev's inequality gives the assertion.
\end{proof}

For each cube $P$, define
$$
 s_P=\kappa\ell(P),\quad B_P=B(z_P,L_0\ell(P)),
$$
where the numbers $\kappa\geq4C_0$, $L_0>2C_0+2\kappa$ are fixed in such a way that $L_0(1-b)>C_0$. The choice depends only on the geometry. By doubling, $\mu(B_P)\asymp\mu(P)$. Notice also that if $Q$ is an ancestor of $P$ distinct from it, then
$$
 d(z_P,z_Q)+L_0\ell(P)\leq(C_0+bL_0)\ell(Q)<L_0\ell(Q).
$$
This proves that $B_P\subseteq B_Q$. In the next lemma the dividing scale is $s_P$. At larger scales we need to know how much the integral can vary as the point ranges over $P$. At the dividing scale and at smaller scales we need a bound for the integral taken outside $B_P$.

\begin{lemma}\label{lem:local}
Assume \eqref{eq:qsize} and \eqref{eq:qsmooth}. For arbitrary $x,y\in P$ we have
\begin{equation}\label{eq:osc}
 \|Q_th(x)-Q_th(y)\|_H\lesssim(s_P/t)^\delta Mh(y),\quad \forall t>s_P,
\end{equation}
and
\begin{equation}\label{eq:tail}
 \|Q_t(h\mathbf1_{X\setminus B_P})(x)\|_H
 \lesssim(t/s_P)^\epsilon Mh(y),\quad \forall 0<t\leq s_P.
\end{equation}
\end{lemma}

\begin{proof}
For $t>s_P$ we have $d(x,y)\leq s_P/2<t/2$. Hence we can apply the bound for the first difference in \eqref{eq:qsmooth} at $y$. We integrate first over $B(y,2t)$, where $D_t(y,z)\asymp t$, and then over the annuli $B(y,2^{j+1}t)\setminus B(y,2^jt)$, where $D_t(y,z)\asymp2^jt$. By doubling on each of these sets, we obtain
\begin{align*}
 \|Q_th(x)-Q_th(y)\|_H
 \lesssim&(s_P/t)^\delta
 \sum_{j\geq0}2^{-j(\epsilon+\delta)}\langle |h|\rangle_{B(y,2^{j+1}t)}\\
 \lesssim&(s_P/t)^\delta Mh(y).
\end{align*}

Suppose now that $0<t\leq s_P$. For $z\in 2^{j+1}B_P\setminus 2^jB_P$ and $j\geq0$, we have by the choice of the radius
$$
 D_t(x,z)\asymp 2^jL_0\ell(P),\quad V(x,D_t(x,z))\asymp\mu(2^{j+1}B_P).
$$
Since $y\in B_P$, each dilate contains this point. Applying \eqref{eq:qsize} on each annulus, we obtain
\begin{align*}
 \|Q_t(h\mathbf1_{X\setminus B_P})(x)\|_H
 \lesssim&(t/s_P)^\epsilon
 \sum_{j\geq0}2^{-j\epsilon}\langle|h|\rangle_{2^{j+1}B_P}\\
 \lesssim&(t/s_P)^\epsilon Mh(y).
\end{align*}
\end{proof}

\subsection{A common sparse family}\label{sec:sharp}

We write $P\leq Q$ if $P$ is a descendant of $Q$ in the dyadic system, allowing equality. A family $\mathcal F$ is $\eta$-sparse if there are pairwise disjoint measurable sets $E_Q\subseteq Q$, indexed by $Q\in\mathcal F$, such that $\mu(E_Q)\geq\eta\mu(Q)$. For each direction $e\in\mathbb C^m$ put
$$
 f_e(y)=\langle f(y),e\rangle,\quad \rho_Q(e)=\langle |f_e|\rangle_{B_Q}.
$$

The use of a common collection for all $e$ is in the spirit of convex body domination as in Nazarov, Petermichl, Treil and Volberg \cite{NPTV2017}. Compare Lerner, Lorist and Ombrosi \cite{LLO2022} concerning local oscillation and sparse bounds for square functions. We need to sum what is discarded each time we pass to a smaller ball. This is where the factor $(t/s_P)^\epsilon$ in \eqref{eq:tail} will be used.

\begin{proposition}\label{prop:directions}
Suppose the conditions of Theorem \ref{thm:scale} hold. Fix a cube $Q_0$ in the dyadic system. With each bounded function $f$ having values in $\mathbb C^m$ and supported in $B_{Q_0}$ we can associate a $1/2$-sparse family $\mathcal F$ of descendants of $Q_0$, to which $Q_0$ itself belongs, so that for almost every $x\in Q_0$
\begin{equation}\label{eq:point}
 G_{(0,s_{Q_0}]}(f_e)(x)^2\lesssim_m
 \sum_{Q\in\mathcal F}\mathbf1_Q(x)\rho_Q(e)^2,\quad \forall e\in\mathbb C^m.
\end{equation}
In particular the same null set is to be used for all choices of $e$.
\end{proposition}

\begin{proof}
We select $Q_0$ first. Suppose a cube $Q$ has already been selected. Apply Lemma \ref{lem:basis} with $\rho_Q$ as seminorm and let $h_i=\mathbf1_{B_Q}f_{u_i}$. Our normalization $\rho_Q(u_i)=1$ means precisely that $\|h_i\|_1=\mu(B_Q)\lesssim\mu(Q)$. We can now use Lemma \ref{lem:weak} and the weak type $(1,1)$ of $M$ to obtain
$$
 \Omega_Q=Q\cap\bigcup_{i=1}^l\{Gh_i+Mh_i>N\},\quad
 \mu(\Omega_Q)\lesssim mN^{-1}\mu(Q).
$$
For $\rho_Q=0$ the union is empty by convention. We may fix $N$ large enough to ensure that for all $f$ and $Q$ the estimate $\mu(\Omega_Q)\leq\mu(Q)/(4D_0)$ holds. We select the maximal cubes $P$ among the descendants of $Q$ satisfying
$$
 \mu(P\cap\Omega_Q)>\mu(P)/(2D_0).
$$
The cube $Q$ fails this condition by the preceding density bound. Differentiation implies that the selected cubes cover almost all of $\Omega_Q$. Their disjointness bounds the sum of their measures by $2D_0\mu(\Omega_Q)\leq\mu(Q)/2$. Since the parent of a maximal cube fails the selection condition, we also have
$$
 \mu(P\cap\Omega_Q)\leq\mu(\widehat P)/(2D_0)\leq\mu(P)/2.
$$

Having chosen a point $y\in P\setminus\Omega_Q$, keep it fixed and let $x\in P$ vary. An application of \eqref{eq:osc} and \eqref{eq:geometric} gives
$$
 G_{(s_P,s_Q]}h_i(x)
 \leq Gh_i(y)+C Mh_i(y)\Big(\int_{t>s_P}(s_P/t)^{2\delta}d\nu(t)\Big)^{1/2}
 \lesssim N.
$$
For $0<t\leq s_P$, we use \eqref{eq:tail} instead, taking $h_i$ as the function and $x$ as the point of evaluation. Recall that $Mh_i(y)\leq N$. We can now pass to an arbitrary vector $e$. In the decomposition of Lemma \ref{lem:basis} we have $f_{e_0}=0$ almost everywhere on $B_Q$, by the definition of the seminorm. Hence $\mathbf1_{B_Q}f_e=\sum_i\overline{c_i}h_i$ almost everywhere, where $|c_i|\leq\rho_Q(e)$. We apply the estimates just proved to the summands and use the triangle inequality to obtain
\begin{equation}\label{eq:onestop}
 G_{(s_P,s_Q]}(\mathbf1_{B_Q}f_e)(x)\lesssim_m\rho_Q(e)
\end{equation}
and
\begin{equation}\label{eq:discard}
 \|Q_t(\mathbf1_{B_Q\setminus B_P}f_e)(x)\|_H
 \lesssim_m(t/s_P)^\epsilon\rho_Q(e),\quad \forall 0<t\leq s_P.
\end{equation}
What remains of the cube is $E_Q=Q\setminus\bigcup P$. Here we have $Gh_i\leq N$ a.e., so that in \eqref{eq:onestop} the lower limit can be taken to be zero. It suffices in each cube to omit the null sets for the finitely many $h_i$. Indeed, the integral defining the operator does not depend on the representative chosen for its argument. We have thus excluded a single null set for all $e$.

We proceed in the same manner in each selected $P$. The sets $E_Q$ are disjoint and their measures are at least $\mu(Q)/2$, respectively. At each selection at most half the total measure remains. Hence the sum of the measures at the $j$-th selection is at most $2^{-j}\mu(Q_0)$. We conclude that for almost every $x\in Q_0$ there are only finitely many selected cubes containing the point. Those containing $x$ are nested, say $Q_0,\ldots,Q_n$ in decreasing order, with $x\in E_{Q_n}$.

Abbreviate $B_j=B_{Q_j}$, $s_j=s_{Q_j}$ and $r_j=\rho_{Q_j}(e)$, putting $s_{n+1}=0$. For the scales in $I_j=(s_{j+1},s_j]$, we want to keep track of what was removed at each of the previous selections, as well as the contribution of the present ball. To this end write
$$
 f_e=\mathbf1_{B_j}f_e+\sum_{i<j}\mathbf1_{B_i\setminus B_{i+1}}f_e.
$$
For the first term we use \eqref{eq:onestop}, with the estimate on $E_{Q_n}$ when $j=n$. For each $i<j$ we have $s_j\leq s_{i+1}$. Hence by \eqref{eq:geometric},
$$
 \Big(\int_{I_j}(t/s_{i+1})^{2\epsilon}d\nu(t)\Big)^{1/2}
 \lesssim_\epsilon (s_j/s_{i+1})^\epsilon.
$$
We apply \eqref{eq:discard} to consecutive cubes $Q_i$ and $Q_{i+1}$ and use the preceding estimate. The triangle inequality then gives
\begin{equation}\label{eq:chain}
 G_{I_j}(f_e)(x)\lesssim_m
 r_j+\sum_{i<j}(s_j/s_{i+1})^\epsilon r_i
 \leq r_j+\sum_{i<j}b^{(j-i-1)\epsilon}r_i.
\end{equation}
The last inequality follows from $s_{k+1}\leq b s_k$, since each cube is a proper descendant of the preceding one. Extend $(r_j)_{j=0}^n$ by zero to $\mathbb Z$. Since the coefficients in \eqref{eq:chain} are summable in the difference of the indices, Young's convolution inequality gives
$$
 G_{(0,s_{Q_0}]}(f_e)(x)^2=\sum_{j=0}^n G_{I_j}(f_e)(x)^2
 \lesssim_m \big(1+(1-b^\epsilon)^{-1}\big)^2\sum_{j=0}^n r_j^2.
$$
This proves \eqref{eq:point}.
\end{proof}

\subsection{An embedding for sparse averages}\label{sec:averages}

The directional weights from Lemma \ref{lem:directions} depend on the cube in our application of the next lemma. If we simply use H\"older's inequality on every cube, we count $|h|^q$ at a point once for every cube containing it. We account for this multiplicity within each cube by sorting its points according to the number of proper descendants to which they belong. For $w\geq0$, let $w(E)=\int_E w d\mu$.

\begin{lemma}\label{lem:tree}
Let $\mathcal T$ be a finite collection of cubes in a single dyadic system. Fix $1<q<\infty$ and put $q'=q/(q-1)$. For each $L\in\mathcal T$ let $b_L\geq0$ be a function on $L$ such that $\langle b_L^{q'}\rangle_L\leq1$. Set $w_L=b_L^{q'}$ and assume that for some $D\geq1$,
\begin{equation}\label{eq:car}
 \sum_{\substack{R\in\mathcal T\\R\leq P}} w_L(R)\leq D w_L(P),
 \quad \forall P,L\in\mathcal T,\ P\leq L.
\end{equation}
Then
\begin{equation}\label{eq:embedding}
 \Big(\sum_{L\in\mathcal T}\mu(L)\langle b_L|h|\rangle_L^q\Big)^{1/q}
 \lesssim_q D^{1/q}\|h\|_q,\quad \forall h\in L^q(X).
\end{equation}
\end{lemma}

\begin{proof}
For $P\in\mathcal T$ put $\Omega_0(P)=P$ and let $\Omega_1(P)$ be the union of the maximal proper descendants of this cube in $\mathcal T$. After $j$ iterations we denote the resulting union by $\Omega_j(P)$. Thus generations are counted in $\mathcal T$ independently of the original dyadic generations.

We fix $L$ and use the same weight $w_L$ on every cube $P\leq L$. Put $N=\lceil2D\rceil$. Since the successive unions are decreasing, it follows from \eqref{eq:car} that
$$
 Nw_L(\Omega_N(P))\leq\sum_{j=1}^N w_L(\Omega_j(P))
 \leq D w_L(P)\leq\frac N2 w_L(P).
$$
We apply this estimate to the disjoint cubes forming $\Omega_{kN}(L)$ and sum over the cubes. By induction we deduce that
$$
 w_L(\Omega_{kN}(L))\leq2^{-k}w_L(L)\leq2^{-k}\mu(L),\quad \forall k\geq0.
$$
Since $\mathcal T$ is finite, the sets $U_k(L)=\Omega_{kN}(L)\setminus\Omega_{(k+1)N}(L)$ partition $L$. Applying H\"older's inequality on each of these sets, we obtain
\begin{align*}
 \mu(L)^{1/q}\langle b_L|h|\rangle_L
 \leq&\sum_{k\geq0}\Big(\frac{w_L(U_k(L))}{\mu(L)}\Big)^{1/q'}\|h\mathbf1_{U_k(L)}\|_q\\
 \leq&\sum_{k\geq0}2^{-k/q'}\|h\mathbf1_{U_k(L)}\|_q.
\end{align*}

For fixed $k$, each point $x$ belongs to at most $N$ sets $U_k(L)$. Indeed, the cubes of $\mathcal T$ containing $x$ form a chain, and $x\in U_k(L)$ if and only if the number of cubes strictly below $L$ in this chain lies between $kN$ and $(k+1)N-1$, inclusive. It follows that
$$
 \sum_{L\in\mathcal T}\|h\mathbf1_{U_k(L)}\|_q^q
 =\int_X|h|^q\sum_{L\in\mathcal T}\mathbf1_{U_k(L)} d\mu\leq N\|h\|_q^q.
$$
Taking the norm in $\ell^q(\mathcal T)$ and applying Minkowski's inequality to the sum over the disjoint parts, we obtain
$$
 \Big(\sum_{L\in\mathcal T}\mu(L)\langle b_L|h|\rangle_L^q\Big)^{1/q}
 \leq N^{1/q}\|h\|_q\sum_{k\geq0}2^{-k/q'}.
$$
Since $N\leq3D$, this proves \eqref{eq:embedding}.
\end{proof}

Suppose that $\mathcal T$ is $\eta$-sparse in $\mathcal D$ and that $w_L$ is the restriction to $L$ of a scalar weight on $X$, also denoted by $w_L$. We give two sufficient conditions for \eqref{eq:car}. For the first, let $1<s<\infty$ and put $[w]_{A_s(\mathcal D)}=\sup_{R\in\mathcal D}[w]_{s,R}$. By H\"older's inequality we have
$$
 \eta\leq\frac{\mu(E_R)}{\mu(R)}
 \leq\Big(\frac{w(E_R)}{w(R)}[w]_{s,R}\Big)^{1/s}.
$$
Let $w=w_L$ and sum over all $R\in\mathcal T$ with $R\leq P$. Since the sets $E_R$ are pairwise disjoint subsets of $P$, we obtain \eqref{eq:car} with
\begin{equation}\label{eq:scalarcar}
 D=\eta^{-s}\sup_{L\in\mathcal T}[w_L]_{A_s(\mathcal D)}.
\end{equation}

For the second condition, we use the local dyadic maximal function
$$
 M_P^{\mathcal D}w(x)=\sup_{\substack{R\in\mathcal D\\x\in R,\ R\leq P}}\langle |w|\rangle_R,\quad x\in P,
$$
and put
$$
 [w]_{A_\infty(\mathcal D)}
 =\sup_{P\in\mathcal D}\frac1{w(P)}\int_P M_P^{\mathcal D}w d\mu.
$$
For $R\leq P$ we have $\eta w_L(R)\leq\mu(E_R)\langle w_L\rangle_R\leq\int_{E_R}M_P^{\mathcal D}w_L d\mu$. Summing in $R$ and using disjointness gives \eqref{eq:car} with
\begin{equation}\label{eq:fwcar}
 D=\eta^{-1}\sup_{L\in\mathcal T}[w_L]_{A_\infty(\mathcal D)}.
\end{equation}

Fix one of the adjacent dyadic systems $\mathcal D$ and let $\mathcal T\subseteq\mathcal D$ be an $\eta$-sparse family. To pass from Proposition \ref{prop:directions} to the matrix estimate, we define
$$
 F_L f(x)=\frac1{\mu(L)}\int_L|W^{1/p}(x)f(y)|d\mu(y).
$$
Put $[W]_{A_p(\mathcal D)}=\sup_{L\in\mathcal D}[W]_{A_p,L}$. In the definition of $[W]_{A_p,L}$ we may replace the domain of both averages by a ball containing $L$ and of comparable measure at the cost of a fixed factor. It follows that $[W]_{A_p(\mathcal D)}\lesssim_p [W]_{A_p}$. For the two families of scalar weights in \eqref{eq:directional} we use the notation
$$
 a_-=\sup_{u\ne0}[|W^{-1/p}u|^{p'}]_{A_\infty(\mathcal D)},\quad
 a_+=\sup_{v\ne0}[|W^{1/p}v|^p]_{A_\infty(\mathcal D)}.
$$
We shall use the quadratic sum in the proof of Theorem \ref{thm:scale} and the sum of first powers in the estimates for singular integrals in Subsection \ref{sec:singular}.

\begin{proposition}\label{p:localquad}
Assume $1<p<\infty$ and $W\in A_p(X;\mathbb C^m)$. Then for each $r\in\{1,2\}$ and every $f\in Y$ we have
\begin{equation}\label{eq:mixed}
 \Big\|\Big(\sum_{L\in\mathcal T}\mathbf1_L(F_L f)^r\Big)^{1/r}\Big\|_p
 \lesssim_{m,p,\eta}[W]_{A_p(\mathcal D)}^{1/p}D_-^{1/p}D_+^{(1/r-1/p)_+}\|f\|_{p,W},
\end{equation}
where $D_-=[W]_{A_p(\mathcal D)}^{1/(p-1)}$ and $D_+=[W]_{A_p(\mathcal D)}$. The same estimate holds when we replace $D_-$ by $a_-$ or $D_+$ by $a_+$, or make both replacements.
\end{proposition}

\begin{proof}
First let $\mathcal T$ be finite. On each $L\in\mathcal T$ use the dual bases given by \eqref{eq:bases}. Since
$
 f(y)=\sum_{i=1}^m\langle W^{1/p}(y)f(y),W^{-1/p}(y)u_i\rangle v_i,
$
it suffices to apply $W^{1/p}(x)$ to both sides and use the triangle inequality to get
$$
 F_L f(x)\leq\sum_{i=1}^m |W^{1/p}(x)v_i|\langle |W^{-1/p}u_i|h\rangle_L,\quad h=|W^{1/p}f|.
$$
We may consider one summand at a time. For a fixed $i$ introduce the notation
$$
 b_L=|W^{-1/p}u_i|,\quad c_L=[W]_{A_p(\mathcal D)}^{-1/p}|W^{1/p}v_i|,\quad d_L=\langle b_Lh\rangle_L.
$$
By the choice of bases in \eqref{eq:bases}, the averages of $b_L^{p'}$ and $c_L^p$ over $L$ are at most one. In view of \eqref{eq:directional}, we can use \eqref{eq:scalarcar}, first with $s=p'$ and then with $s=p$, to verify \eqref{eq:car}. The constants so obtained are bounded by $C_{p,\eta}D_-$ in the first instance and $C_{p,\eta}D_+$ in the second. In either instance we have the alternative bound of \eqref{eq:fwcar}, since the normalizing constant has no effect on the scalar characteristic. For the first weight Lemma \ref{lem:tree} with $q=p$ gives
\begin{equation}\label{eq:input}
 \Big(\sum_{L\in\mathcal T}\mu(L)d_L^p\Big)^{1/p}
 \lesssim_{p,\eta}D_-^{1/p}\|h\|_p.
\end{equation}

Write $U=\sum_{L\in\mathcal T}\mathbf1_L c_L^r d_L^r$. For $p\leq r$ the function given by the power $p/r$ is subadditive, so that
$$
 \int_X U^{p/r}d\mu\leq\sum_{L\in\mathcal T}d_L^p\int_L c_L^p d\mu
 \leq\sum_{L\in\mathcal T}\mu(L)d_L^p.
$$
It remains to consider $p>r$. Put $v=(p/r)'$ and take $g\geq0$, $\|g\|_v=1$. We first use H\"older's inequality in the summation in $L$. For the second factor we shall use Lemma \ref{lem:tree} with $q=v$, substituting $c_L^r$ for $b_L$. Note that this time the weight occurring in the hypothesis of the lemma is precisely $(c_L^r)^{v'}=c_L^p$. Using \eqref{eq:input} for the first factor we find
\begin{align*}
 \int_X Ug d\mu
 =&\sum_{L\in\mathcal T}\mu(L)d_L^r\langle c_L^r g\rangle_L\\
 \leq&\Big(\sum_{L\in\mathcal T}\mu(L)d_L^p\Big)^{r/p}
 \Big(\sum_{L\in\mathcal T}\mu(L)\langle c_L^r g\rangle_L^v\Big)^{1/v}\\
 \lesssim&_{p,\eta}D_-^{r/p}D_+^{1/v}\|h\|_p^r.
\end{align*}
In the latter case we take the supremum over $g$ and use $1/(rv)=1/r-1/p$. The estimates in the two cases now read
$$
 \|U^{1/r}\|_p\lesssim_{p,\eta}D_-^{1/p}D_+^{(1/r-1/p)_+}\|h\|_p.
$$
Finally we put back the factor $[W]_{A_p(\mathcal D)}^{1/p}$ and sum over $i$, using the triangle inequality in $L^p(X;\ell^r)$. This proves \eqref{eq:mixed} when the collection is finite. An increasing sequence of finite subcollections exhausting the given one gives the general assertion by monotone convergence.
\end{proof}

\

\section{Upper bounds and sharpness}\label{sec:weighted}

Let us first see how to use the freedom of choosing the direction separately at each point in the scalar estimate. We shall do so in the proof of Theorem \ref{thm:scale} for the upper estimates and also in the case of singular integrals. To see that the powers are best possible, we write the Haar differences as integral operators on a fixed probability space with an ultrametric.

\subsection{Vertical and conical square functions}\label{sec:vertical}

Let $f$ be bounded and supported in $B_{Q_0}$, and let $\mathcal F$ be the family given by Proposition \ref{prop:directions}. For each $Q\in\mathcal F$, choose a cube $L=L(Q)$ in one of the adjacent dyadic systems such that
$$
 B_Q\subseteq L,\quad \mu(L)\lesssim\mu(B_Q)\lesssim\mu(Q).
$$
All the sets $E_Q$ associated with a given $L$ are disjoint, lie in $L$ and have measure at least $\eta\mu(L)$ for a fixed $\eta>0$. Thus the multiplicity of $L$ is at most $\eta^{-1}$. Retaining one of these sets for each distinct cube gives an $\eta$-sparse family $\mathcal T_{\mathcal D}$ in each dyadic system $\mathcal D$.

Denote the coordinate vectors by $e_1,\ldots,e_m$ in $\mathbb C^m$. Since the exceptional set in \eqref{eq:point} is independent of the direction we can take $e=W^{1/p}(x)e_j$ at each point outside it. The matrix $W^{1/p}(x)$ being Hermitian, $f_e(y)$ is the $j$-th entry of $W^{1/p}(x)f(y)$. As the matrix does not depend on the integration variable, it follows that $Q_t(f_e)(x)$ is the $j$-th entry of $W^{1/p}(x)Q_tf(x)$. Furthermore
$$
 \rho_Q(W^{1/p}(x)e_j)\leq\frac{1}{\mu(B_Q)}\int_{B_Q}|W^{1/p}(x)f(y)|d\mu(y)
 \leq\frac{\mu(L)}{\mu(B_Q)}F_L f(x).
$$
Summing \eqref{eq:point} over $j$ and counting each larger cube with its multiplicity, we obtain for almost every $x\in Q_0$
$$
 \int_{t\leq s_{Q_0}}\|W^{1/p}(x)Q_tf(x)\|_{H^m}^2d\nu(t)
 \lesssim_m\sum_{\mathcal D}\sum_{L\in\mathcal T_{\mathcal D}}\mathbf1_L(x)(F_L f(x))^2.
$$
The outer sum is finite. We take square roots and apply the triangle inequality. For each of the finitely many systems we use \eqref{eq:mixed} with $r=2$. As $[W]_{A_p(\mathcal D)}\lesssim_p [W]_{A_p}$, we get the following power of $[W]_{A_p}$
$$
 \frac1p+\frac1{p(p-1)}+\Big(\frac12-\frac1p\Big)_+=\beta(p).
$$

Fix a point $o\in X$. For large $R$, the support of $f$ lies in $B(o,R)$. Apply adjacency to an enlargement of this ball. Taking the dilation sufficiently large, we get a cube $Q_0$ which contains $B(o,R)$ and for which $s_{Q_0}\geq R$. We do not have to make these cubes increase with the radius. Indeed, we may restrict both integrals on the left, the outer one to $x\in B(o,R)$ and the inner one to $t\leq R$. We now have an increasing family of integrals bounded independently of $R$ and the assertion follows on letting $R\to\infty$ by monotone convergence.

Density alone gives an extension. For Section \ref{ex:section} we need to identify it, since there we shall integrate functions from the weighted space directly against the kernel.

\begin{lemma}\label{lem:extension}
Assume \eqref{eq:qsize} and let $W\in A_p(X;\mathbb C^m)$. Fix $(x,t)$. Then $\int_X q_t(x,y)f(y)d\mu(y)$ is absolutely convergent in $H^m$ and is a continuous linear function of its argument in $Y$. In particular, the class of bounded functions of bounded support may be used in computing the best constant in either estimate of \eqref{eq:upper} on $Y$.
\end{lemma}

\begin{proof}
Fix $B=B(x,t)$. To see how the averages we need on larger balls depend on the radius, put $w=|W^{-1/p}e_i|^{p'}$. From H\"older's inequality, applied to $\mathbf1_B=w^{1/p'}w^{-1/p'}\mathbf1_B$ on $2^jB$, and then from \eqref{eq:directional} we have
$$
 \Big(\frac{\mu(B)}{\mu(2^jB)}\Big)^{p'}
 \leq\frac{w(B)}{w(2^jB)}[w]_{p',2^jB}
 \leq [W]_{A_p}^{1/(p-1)}\frac{w(B)}{w(2^jB)},\quad \forall j\geq0.
$$
Thus on taking the power $1/p'$ we get a bound for each of the columns of $W^{-1/p}$ separately. Adding, we arrive at
$$
 \frac{\big\|\|W^{-1/p}\|\big\|_{L^{p'}(2^jB)}}{\mu(2^jB)}
 \lesssim_{m,p}[W]_{A_p}^{1/p}\frac{\big\|\|W^{-1/p}\|\big\|_{L^{p'}(B)}}{\mu(B)}.
$$
Lemma \ref{lem:directions} ensures that the right hand side is finite. On the annulus $2^jB\setminus 2^{j-1}B$ with $j\geq1$ one has $D_t(x,y)\asymp 2^jt$. We use \eqref{eq:qsize} and the doubling property to estimate the kernel, and apply H\"older's inequality separately on the annuli and on $B$. We obtain
$$
 \int_X\|q_t(x,y)\|_H|f(y)|d\mu(y)
 \lesssim \|f\|_{p,W}\sum_{j\geq0}2^{-j\epsilon}
 \frac{\big\|\|W^{-1/p}\|\big\|_{L^{p'}(2^jB)}}{\mu(2^jB)}.
$$
We have estimated the input by $|f|\leq\|W^{-1/p}\||W^{1/p}f|$. The estimate on dilates of the ball gives a single bound for all the quotients in this sum, which leaves a geometric series with $\epsilon>0$.

Given $f\in Y$, put $f_n=f\mathbf1_{B(o,n)\cap\{|f|\leq n\}}$. Since $\|f_n-f\|_{p,W}\to0$ by dominated convergence, the continuity just established gives $Q_tf_n(x)\to Q_tf(x)$ for every $(x,t)$. For either square function we may now use Fatou's lemma in the defining integral. A second use of the lemma in the variable $x$ proves the desired estimate for $f$. The reverse triangle inequality for the norm under consideration bounds the difference in absolute value by the square function applied to $f-f_n$. Hence we also have convergence in $L^p(X)$ and the extension is unique.
\end{proof}

To deduce the conical estimate from the vertical one, we include the integration over the ball in the Hilbert space norm. Let $\chi$ be a cutoff equal to one on $[0,1]$, linear on $[1,2]$ and zero on $[2,\infty)$. Let $\widehat Q_t$ be the integral operator with kernel
\begin{equation}\label{eq:lift}
 \widehat q_t(x,z)(y)=\frac{\chi(d(x,y)/(at))}{V(y,at)^{1/2}}q_t(y,z)
\end{equation}
with values in $L^2(X;H)$. Doubling implies that $X$ is separable. As $\mu$ is a $\sigma$-finite Borel measure, this Hilbert space is separable as well.

Let $D=D_t(x,z)$. We need only consider points in the support of the cutoff. For these points the triangle inequality implies $D_t(y,z)\asymp_a D$ and hence, by doubling, $V(y,D_t(y,z))\asymp_a V(x,D)$. The same comparison of volumes at the scale of the cutoff shows that
$$
 \int_{B(x,2at)}\frac{d\mu(y)}{V(y,at)}
 \lesssim \frac{V(x,2at)}{V(x,at)}\lesssim 1.
$$
We conclude from \eqref{eq:qsize} that the kernel $\widehat q_t$ has the required size. Take $h$ bounded and of bounded support. The integral against this kernel is absolutely convergent in the new Hilbert space, and at almost every $y$ it is given by $\chi(d(x,y)/(at))Q_th(y)/V(y,at)^{1/2}$ by Fubini's theorem. Of the two integrations in the square of the norm, let us now do the one over the vertex first. Since
$$
 \int_X\frac{\chi(d(x,y)/(at))^2}{V(y,at)}d\mu(x)
 \leq\frac{V(y,2at)}{V(y,at)}\leq C_\mu,
$$
we have by Tonelli's theorem, and then by \eqref{eq:energy},
$$
 \int\|\widehat Q_th\|_{L^2(X;L^2(X;H))}^2d\nu(t)
 \leq C_\mu C_2^2\|h\|_{L^2(X)}^2.
$$
We pass to all of $L^2(X)$ by density. The cutoff $\chi$ being one on the rescaled ball of integration, we have $S^a_{Q,W}f\leq G_{\widehat Q,W}f$.

For the second variable take $h=d(z,z')\leq D/2$. The preceding comparability permits a choice of $c_a>0$ for which $c_aD\leq D_t(y,z)/2$ on the support of the cutoff. For $h\leq c_aD$ we can therefore use the second variable regularity of $q_t$, gaining the factor $(h/D)^\delta$. In the range $c_aD<h\leq D/2$ we still have $D_t(x,z')\asymp D$. We estimate the two kernel values at $z$ and $z'$ separately by size, which suffices as $(h/D)^\delta\geq c_a^\delta$.

Only the cutoff varies with the first argument. If $h=d(x,x')\leq D/2$, then $D_t(x',z)\asymp D$ and the size estimate is uniform on the union of the two supports. The Lipschitz bound and boundedness of the cutoff give a difference of at most $C_a\min\{1,h/t\}$. Choose $0<\gamma\leq\delta$ with $\gamma<\epsilon$ and note that
$$
 (t/D)^\epsilon\min\{1,h/t\}\leq(t/D)^{\epsilon-\gamma}(h/D)^\gamma.
$$
For the kernel \eqref{eq:lift}, we have proved \eqref{eq:qsmooth} with the pair $\epsilon-\gamma$, $\gamma$ in place of $\epsilon$, $\delta$. We may now apply the vertical estimate to $\widehat Q$ and appeal to Lemma \ref{lem:extension} to conclude \eqref{eq:upper}. In the argument for the conical square function only the cutoff needed to be regular in the first variable, so no such assumption on $q_t$ is needed.

\subsection{A consequence for singular integrals}\label{sec:singular}

We shall also choose directions pointwise for singular integrals. Here we sum the norms along each chain of selected cubes by the triangle inequality, which calls for \eqref{eq:mixed} with $r=1$.

\begin{corollary}\label{mw:main}
Let $T:L^2(X)\longrightarrow L^2(X;H)$ be linear and bounded. Assume $T$ has a measurable kernel $k$ giving the action of the operator on every bounded function of bounded support off the closed support of that function. With $R=d(x,y)>0$, suppose that
$$
 \|k(x,y)\|_H\lesssim V(x,R)^{-1},
$$
and that for $d(x,x')\leq cR$, where $0<c<1$ is fixed,
$$
 \|k(x,y)-k(x',y)\|_H+\|k(y,x)-k(y,x')\|_H
 \lesssim \frac{\omega(d(x,x')/R)}{V(x,R)}.
$$
Assume here that $\omega$ is increasing, with $\omega(0)=0$ and $\int_0^1\omega(s)ds/s<\infty$. For every $1<p<\infty$ and $W\in A_p(X;\mathbb C^m)$, the coordinatewise action of $T$ then admits a unique bounded extension with
$$
 \|W^{1/p} Tf\|_{L^p(X;H^m)}\lesssim [W]_{A_p}^{1+1/[p(p-1)]}\|f\|_{p,W},\quad \forall f\in Y.
$$
Only $m,p,C_\mu,c$, the norm of $T$, the constants in the size and continuity bounds and the Dini integral enter the implicit constant.
\end{corollary}

\begin{proof}
The scalar case can be found in \cite{CMNPR2026}. For the case of a general Hilbert space $H$ let us go back to Lemma \ref{lem:weak} and replace $Gh$ by $\|Th\|_H$. We decompose the argument as there and use the $L^2$ boundedness of $T$ on the good part. For a bad cube we take $J^*$ a little larger if necessary, the new dilation depending only on $c$. The reason for doing this is that outside the ball we wish to apply the smoothness estimate after subtracting $k(x,z_J)$ from the kernel in the integral for $Tb_J$. The subtraction is permissible by cancellation. Integration on an annulus gives, by doubling,
$$
 \int_{2^{j+1}J^*\setminus 2^jJ^*}\|Tb_J(x)\|_H d\mu(x)
 \lesssim \omega(2^{-j-1})\|b_J\|_{L^1(X)},\quad \forall j\geq0.
$$
The inequality $\sum_{j\geq0}\omega(2^{-j-1})\leq(\log 2)^{-1}\int_0^1\omega(s)ds/s$ shows that the sum of the annular bounds is finite. We can now follow the proof of the lemma to obtain weak type $(1,1)$.

We repeat the stopping argument of Proposition \ref{prop:directions} with $\|Th_i\|_H$ replacing $Gh_i$. We may need to enlarge $L_0$ by a factor depending on $c$. Suppose that $P$ is one of the immediate successors of $Q$ in the selected family. At every point $y\in P\setminus\Omega_Q$ we have
$$
 \|h_i\mathbf1_{B_P}\|_{L^1(X)}
 \leq\mu(B_P)Mh_i(y)\lesssim N\mu(P).
$$
By weak type $(1,1)$ and the last inequality the union, over the $l\leq m$ indices, of the sets where $\|T(h_i\mathbf1_{B_P})\|_H$ exceeds $C_mN$ has measure less than $\mu(P)/2$ for $C_m$ large enough. Since $\mu(P\setminus\Omega_Q)\geq\mu(P)/2$, choose $z$ there with all local norms at most $C_mN$ and all exterior terms given by their kernel integrals. Subtracting at $z$, we bound $\|T(h_i\mathbf1_{X\setminus B_P})(z)\|_H$ by $(1+C_m)N$.

For almost every $x\in P$, subtraction of the two kernel integrals and decomposition as in \eqref{eq:tail} give the following bound. Here $L_0$ is taken large enough that the arguments of the modulus are bounded successively by one half, one quarter and so on, and we use the Dini condition to sum.
\begin{align*}
 &\|T(h_i\mathbf1_{X\setminus B_P})(x)-T(h_i\mathbf1_{X\setminus B_P})(z)\|_H\\
 \lesssim&\sum_{j\geq0}\omega(2^{-j-1})\langle |h_i|\rangle_{2^{j+1}B_P}
 \lesssim Mh_i(z)\leq N.
\end{align*}
Using Lemma \ref{lem:basis} we conclude that the image of $f_e\mathbf1_{B_Q\setminus B_P}$ is bounded on $P$ in norm by $C_m\rho_Q(e)$. On $E_Q$ we know from the definition of $\Omega_Q$ that the same is true of the image of $f_e\mathbf1_{B_Q}$. Let us sum these inequalities at a point $x\in Q_0$ lying in only finitely many selected cubes. These cubes form a chain. We use the first inequality for consecutive cubes in the chain, and the second for its last member. This proves, almost everywhere,
$$
 \|T(f_e)(x)\|_H\lesssim_m\sum_{Q\in\mathcal F}\mathbf1_Q(x)\rho_Q(e).
$$
There is a single exceptional set for all $e$. This follows by linearity, since there are only finitely many coordinates and we are dealing with a countable family of cubes. Hence we may take $e=W^{1/p}(x)e_j$. Passing to the adjacent systems, we apply \eqref{eq:mixed} with $r=1$ and get the following exponent of $[W]_{A_p}$,
$$
 \frac1p+\frac1{p(p-1)}+1-\frac1p=1+\frac1{p(p-1)}.
$$
For a given bounded function of bounded support let the balls containing its support increase to $X$. The estimate is uniform in these balls. This proves the result on a dense subspace of $Y$, whence the existence and uniqueness of the extension.
\end{proof}

\subsection{Sharpness on a dyadic ultrametric space}\label{sec:optimality}

We shall work throughout the proof of sharpness with Lebesgue measure on $X=[0,1)$ and with a single family of operators. Let $\mathcal D_j$ be the dyadic partition into half-open intervals of length $t_j=2^{-j}$, $j\geq0$, and put $\mathcal D=\bigcup_{j\geq0}\mathcal D_j$. For distinct $x,y$ take $d(x,y)$ to be the length of the smallest interval in $\mathcal D$ containing both. Such an interval exists since successive bisections eventually separate the points. Set $d(x,x)=0$. Of the intervals thus associated to $x,y$ and $y,z$ for three distinct points, one contains the other, since both contain $y$. Consequently
$$
 d(x,z)\leq\max\{d(x,y),d(y,z)\},\quad \forall x,y,z\in X.
$$
Observe that for $x\in I\in\mathcal D_j$ the distance of $x$ to points of $I$ never exceeds $t_j$ whereas its distance to any point not in $I$ is at least $2t_j$. Consequently $B(x,r)=I$ if $t_j<r\leq2t_j$. Of course $B(x,r)=X$ if $r>1$. In particular $V(x,2r)\leq2V(x,r)$. Moreover there is no distinction between taking the supremum in \eqref{mw:ap} over all balls and taking it over $\mathcal D$.

The Haar function of a dyadic interval $I$ is constant on each of the two halves $I_-$ and $I_+$, the left and the right half, respectively. Taking the sign to be positive on the left and normalizing the function to have norm one in the unweighted Hilbert space, we write
$$
 h_I=|I|^{-1/2}(\mathbf1_{I_-}-\mathbf1_{I_+}),\quad
 \langle f,h_I\rangle=\int_I f(y)h_I(y)d\mu(y),
$$
and the dyadic square function considered in \cite{HPV2019,I2020} is given by
\begin{equation}\label{eq:haar}
 (S_W^{\mathcal D}f(x))^2
 =\sum_{I\in\mathcal D}\frac{|W^{1/p}(x)\langle f,h_I\rangle|^2}{|I|}\mathbf1_I(x).
\end{equation}
To obtain this sum up to a constant, we use disjointness of the intervals of a given generation. On the range $t_j\leq t<2t_j$ let the operator be the orthogonal projection onto the span of the Haar functions of generation $j$. Its kernel is given along with the projection by
$$
 Q_tf=\sum_{I\in\mathcal D_j}\langle f,h_I\rangle h_I,\quad
 q_t(u,v)=\sum_{I\in\mathcal D_j} h_I(u)h_I(v).
$$
We put $Q_t=0$ and $q_t=0$ when $t\geq2$. The factor $c_\nu=\nu([t_j,2t_j))$ from integration over the scales is independent of the generation. It is $1$ for dyadic counting measure and $\log 2$ for $dt/t$. At any finite level the Haar functions down to that level, together with the constant function, form an orthonormal basis of the space of step functions on the partition one level finer. As these spaces have dense union in $L^2(X)$, we obtain from Parseval's identity
$$
 \int\|Q_th\|_{L^2(X)}^2d\nu(t)
 =c_\nu\sum_{I\in\mathcal D}|\langle h,h_I\rangle|^2
 =c_\nu\Big\|h-\int_X h d\mu\Big\|_{L^2(X)}^2.
$$

To check the size and smoothness conditions let $t_j\leq t<2t_j$. Disjointness of the supports at this generation gives the exact formula
$$
 |q_t(u,v)|=t_j^{-1}\mathbf1_{\{d(u,v)\leq t_j\}}.
$$
We have $t_j\leq D_t(u,v)<3t_j$ and $V(u,D_t(u,v))\asymp t_j$ on the indicated support. This proves \eqref{eq:qsize}. Let $d(u,u')\leq D_t(u,v)/2$. When $d(u,v)>t_j$, we necessarily have $d(u,v)\geq2t_j>t$ by the dyadic definition of the distance. It follows that $d(u,u')<d(u,v)$, whence $d(u',v)=d(u,v)$ by the ultrametric inequality. In particular both terms in the difference vanish. When $d(u,v)\leq t_j$, the Haar function of the current generation through $u$ is constant on each half of its supporting interval. The difference can therefore be nonzero only for $d(u,u')>t_j/2$. For such a pair, $d(u,u')/D_t(u,v)>1/6$ and hence
$$
 |q_t(u,v)-q_t(u',v)|\leq 2t_j^{-1}
 \lesssim_{\epsilon,\delta}\kappa_t(u,v)
 \Big(\frac{d(u,u')}{D_t(u,v)}\Big)^\delta.
$$
Symmetry gives the bound for the second term in \eqref{eq:qsmooth} upon exchanging the variables.

Choose $x\in I\in\mathcal D_j$. When we hold the matrix fixed at $x$, the two signs of the Haar function give the same squared norm. It follows that
$$
 |W^{1/p}(x)Q_tf(y)|^2
 =\frac{|W^{1/p}(x)\langle f,h_I\rangle|^2}{|I|},\quad \forall y\in I,\quad t_j\leq t<2t_j.
$$
Taking $y=x$ and integrating in $t$, we obtain $G_{Q,W}f(x)^2=c_\nu(S_W^{\mathcal D}f(x))^2$. For the conical square function we restrict the integral to $B(x,at)\cap I$. The two intervals are nested since both contain the vertex. Moreover, by the ultrametric inequality, $B(y,at)=B(x,at)$ whenever $y\in B(x,at)$. Since $V(x,at)\leq at<2at_j$, we have
\begin{align*}
 \int_{B(x,at)}\frac{|W^{1/p}(x)Q_tf(y)|^2}{V(y,at)}d\mu(y)
 \geq&\min\Big\{1,\frac{t_j}{V(x,at)}\Big\}
 \frac{|W^{1/p}(x)\langle f,h_I\rangle|^2}{|I|}\\
 \geq&\frac{1}{\max\{1,2a\}}\frac{|W^{1/p}(x)\langle f,h_I\rangle|^2}{|I|}.
\end{align*}
We integrate this inequality over $[t_j,2t_j)$ and sum in $j$ to obtain
$$
 (S^a_{Q,W}f(x))^2\geq\frac{c_\nu}{\max\{1,2a\}}(S_W^{\mathcal D}f(x))^2.
$$
For dyadic counting measure and $a=2$, the identity $B(x,2t_j)=I$ gives equality between the conical square function and the dyadic one.

In the range $p>2$ we adapt a construction of Jiao, Quan, Wu and Xie \cite{JQWX2026}. We choose the slopes in the triangular matrix and in the test function so that the normalized Haar coefficient of the test function is the same unit vector on every retained interval.

For fixed $p>2$, take $R$ sufficiently large and put
$$
 r=2-R^{-1/(p-1)},\quad s=2-R^{-1},\quad \ell=r^{1/p'}s^{1/p}.
$$
We have $3/2\leq r\leq\ell\leq s<2$. The arithmetic-geometric mean inequality gives $\ell\leq r/p'+s/p$, and consequently
$$
 \frac{2-r}{p'}\leq2-\ell\leq2-r=R^{-1/(p-1)}.
$$

Set $\mathcal C_0=\{X\}$ and $\sigma_X=0$. For each $I\in\mathcal C_n\subseteq\mathcal D_{2n}$, define the slopes of its two halves by
$$
 \sigma_{I_-}=\sigma_I+\ell^{-n},\quad
 \sigma_{I_+}=\sigma_I-\ell^{-n}.
$$
If $J$ is either half, assign the slope $\sigma_J$ to both children of $J$. We stop on $J_-$ and continue on $J_+$. As $I$ ranges over $\mathcal C_n$, the intervals $J_-$ form $\mathcal E_{n+1}$ and the intervals $J_+$ form $\mathcal C_{n+1}$. Thus for each $I\in\mathcal C_n$ we retain two grandchildren and stop on the other two. At every subsequent stage half the remaining length is retained and the other half belongs to the new stopping intervals. It follows that
\begin{equation}\label{eq:stopping-length}
 \sum_{\substack{L\in\mathcal E_k\\ L\subseteq I}}|L|
 =\sum_{\substack{L\in\mathcal C_k\\ L\subseteq I}}|L|
 =2^{n-k}|I|,\quad \forall k>n.
\end{equation}
The stopping intervals are pairwise disjoint and cover $X$ up to a null set, since the total length of the intervals in $\mathcal C_k$ tends to zero. For $L\in\mathcal E_k$ contained in $I\in\mathcal C_n$, summing the successive changes of slope gives
$$
 |\sigma_L-\sigma_I|\leq\sum_{i=n}^{k-1}\ell^{-i}\leq3\ell^{-n}.
$$

On each $L\in\mathcal E_k$, set $\sigma(x)=\sigma_L$ and define
$$
 \alpha(x)=\alpha_k=r^{-(k-1)/p'},\quad
 \tau(x)=\tau_k=R^{-1/p}s^{(k-1)/p}.
$$
We define the triangular matrix and the associated weight by
$$
 B(x)=\begin{pmatrix}
 \alpha(x)&0\\ -\tau(x)\sigma(x)&\tau(x)
 \end{pmatrix},\quad
 W(x)=(B(x)^*B(x))^{p/2},
$$
with the convention $B=W=I_2$ on the exceptional null set. The matrix $B(x)$ is everywhere invertible, so $B(x)=U(x)W^{1/p}(x)$ is its polar decomposition with $U(x)$ unitary. This gives the equality $|B(x)v|=|W^{1/p}(x)v|$ for each $v\in\mathbb C^2$. In bounding the characteristic it is useful to write
\begin{equation}\label{eq:triangular}
 \begin{split}
 U(x)W^{1/p}(x)W^{-1/p}(y)U(y)^*=&B(x)B(y)^{-1}\\
 =&\begin{pmatrix}
 \alpha(x)/\alpha(y)&0\\
 \tau(x)(\sigma(y)-\sigma(x))/\alpha(y)&\tau(x)/\tau(y)
 \end{pmatrix}.
 \end{split}
\end{equation}

In the matrix in \eqref{eq:triangular} the slopes occur only as a difference in the lower left entry. When we estimate that entry, the decay of this difference cancels the factors depending on the generation.

\begin{lemma}\label{lem:triangular-ap}
The matrix weight constructed above satisfies $[W]_{A_p(X;\mathbb C^2)}\lesssim_p R$.
\end{lemma}

\begin{proof}
Given $I\in\mathcal D$, put
$$
 M_I=\Big(\frac1{|I|}\int_I
 \Big(\frac1{|I|}\int_I\|B(x)B(y)^{-1}\|^{p'}d\mu(y)\Big)^{p/p'}
 d\mu(x)\Big)^{1/p}.
$$
The identity \eqref{eq:triangular} and unitary invariance of the norm reduce matters to an estimate for $M_I^p$ independent of the interval $I$. Let $I\in\mathcal C_n$. If a function $u$ has the same value $u_k\geq0$ on all intervals of $\mathcal E_k$ for each fixed generation, then \eqref{eq:stopping-length} yields $\langle u\rangle_I=\sum_{k>n}2^{n-k}u_k$. Each of the following four averages is a geometric sum. We get
$$
 \langle\alpha\rangle_{p,I}^p
 =\frac{r^{-(p-1)n}}{2-r^{-(p-1)}},\quad
 \langle\alpha^{-1}\rangle_{p',I}^{p'}
 =\frac{r^n}{2-r},
$$
$$
 \langle\tau\rangle_{p,I}^p
 =\frac{R^{-1}s^n}{2-s}=s^n,\quad
 \langle\tau^{-1}\rangle_{p',I}^{p'}
 =\frac{R^{1/(p-1)}s^{-n/(p-1)}}{2-s^{-1/(p-1)}}.
$$
For $I=X$, the formulas above and the bound $|\sigma|\leq3$ show that both $\|B\|^p=\|W\|$ and $\|B^{-1}\|^{p'}=\|W^{-1/(p-1)}\|$ are integrable.

For almost all $x,y\in I$, the estimate for the increments of the slopes gives $|\sigma(x)-\sigma(y)|\leq6\ell^{-n}$. Bounding the operator norm by the sum of the absolute values of the three entries in \eqref{eq:triangular} and applying the triangle inequality in the mixed norm, we obtain
\begin{align*}
 M_I\leq&\langle\alpha\rangle_{p,I}\langle\alpha^{-1}\rangle_{p',I}
 +\langle\tau\rangle_{p,I}\langle\tau^{-1}\rangle_{p',I}
 +6\ell^{-n}\langle\tau\rangle_{p,I}\langle\alpha^{-1}\rangle_{p',I}\\
 \lesssim&_p (2-r)^{-1/p'}+R^{1/p}
 +\ell^{-n}s^{n/p}r^{n/p'}(2-r)^{-1/p'}
 \lesssim_p R^{1/p}.
\end{align*}
In the last step we used $(2-r)^{-1/p'}=R^{1/p}$. The identity $\ell^n=s^{n/p}r^{n/p'}$ accounts for the cancellation of the factors depending on the generation.

On every dyadic subinterval of a stopping interval the weight is constant, so that $M_I=1$. What other intervals are there? Apart from the ones already treated, each $J$ is the half of an $I\in\mathcal C_n$ for some $n$. Pass from $J$ to $I$ in the two integrals. The factor coming from the denominators is $2^{1/p+1/p'}=2$ in the estimate of $M_J$. This gives $M_J\leq2M_I$ and finishes the proof.
\end{proof}

Let $v(u)=(1,u)^{\rm T}$. For $x\in L\in\mathcal E_k$ the first row of $B(x)$ acting on $v(\sigma_L)$ gives the first coordinate of $\alpha_k e_1$ and the second row gives zero. On the other hand, the image of $e_2$ is $\tau_k e_2$. Here $e_1,e_2$ stand for the coordinate vectors.

\begin{lemma}\label{lem:sharp-high}
Suppose $p>2$. To each sufficiently large $R$ there corresponds a nonzero $f\in L^p(X,W;\mathbb C^2)$ satisfying
$$
 \|S_W^{\mathcal D}f\|_{L^p(X)}
 \gtrsim_p R^{1/2+1/[p(p-1)]}\|f\|_{L^p(X,W;\mathbb C^2)}.
$$
\end{lemma}

\begin{proof}
We put on $L\in\mathcal E_k$ the value $f(x)=(2-\ell)\ell^{k-1}v(\sigma_L)$, and $f=0$ elsewhere. In view of $|\sigma_L|\leq3$ and $\ell<2$, convergence of $\sum_{k\geq1}2^{-k}\ell^{k-1}$ gives, by \eqref{eq:stopping-length}, $f\in L^1(X;\mathbb C^2)$. Multiplication by the triangular matrix leaves only the first component. Hence, since $\ell^p r^{-(p-1)}=s$ and $2-\ell\asymp_p R^{-1/(p-1)}$, we have
\begin{align*}
 \|f\|_{L^p(X,W;\mathbb C^2)}^p
 =&(2-\ell)^p\sum_{k\geq1}2^{-k}\ell^{p(k-1)}\alpha_k^p\\
 =&\frac{(2-\ell)^p}{2-s}\asymp_p R^{-1/(p-1)}.
\end{align*}

Fix $I\in\mathcal C_n$ and $k>n$. Restrict attention to the members of $\mathcal E_k$ lying in $I$. Whenever the slope changes in the intervening generations, the two halves of the parent contain equal total lengths of these intervals. In the sum weighted by length, the two opposite increments therefore cancel. Thus
$$
 \sum_{\substack{L\in\mathcal E_k\\L\subseteq I}}|L|\sigma_L
 =2^{n-k}|I|\sigma_I.
$$
The map $v$ is affine. Using the preceding equality and \eqref{eq:stopping-length}, we therefore have
$$
 \langle f\rangle_I
 =(2-\ell)\sum_{k>n}2^{n-k}\ell^{k-1}v(\sigma_I)
 =\ell^n v(\sigma_I).
$$
Write $J$ for either half of $I$. The value on $J_-\in\mathcal E_{n+1}$ is prescribed by the definition of the test function. Its average on $J_+\in\mathcal C_{n+1}$ is given by the preceding computation. As both children have the same slope $\sigma_J$, it follows that
$$
 \langle f\rangle_J=\tfrac12\big((2-\ell)\ell^n+\ell^{n+1}\big)v(\sigma_J)
 =\ell^n v(\sigma_J).
$$
Both averages have the same first component. Their second components differ according to the identity $\sigma_{I_-}-\sigma_{I_+}=2\ell^{-n}$, so
$$
 |I|^{-1/2}\langle f,h_I\rangle
 =\tfrac12(\langle f\rangle_{I_-}-\langle f\rangle_{I_+})
 =e_2.
$$

Fix $L\in\mathcal E_k$. There is one and only one member of $\mathcal C_n$ containing this stopping interval for each $0\leq n<k$. If $x\in L$, the contribution of just these $k$ terms to \eqref{eq:haar} gives
$$
 (S_W^{\mathcal D}f(x))^2\geq k|W^{1/p}(x)e_2|^2=k\tau_k^2.
$$
Integrating over the stopping intervals, we obtain
$$
 \|S_W^{\mathcal D}f\|_{L^p(X)}^p
 \geq R^{-1}\sum_{k\geq1}2^{-k} k^{p/2}s^{k-1}
 \gtrsim_p R^{p/2}.
$$
For the second bound, take the part of the sum indexed by $R\leq k\leq2R$. Each of these indices satisfies $(s/2)^{k-1}\geq(1-1/(2R))^{2R}\geq1/4$, and their number is at least $R/2$. We take $p$-th roots of the resulting bound and compare with the weighted norm obtained at the start of the proof.
\end{proof}

For $1<p\leq2$ it suffices to use the scalar examples in \cite{I2020,L2011}. We include the computation to show that the same ultrametric space works for every $p$.

\begin{proposition}\label{p:sharpmodel}
For fixed $1<p<\infty$ and $\theta\geq0$, suppose the bound
$$
 \|S_W^{\mathcal D}f\|_{L^p(X)}
 \leq C_p[W]_{A_p(X;\mathbb C^2)}^\theta
 \|f\|_{L^p(X,W;\mathbb C^2)}
$$
holds whenever $W\in A_p(X;\mathbb C^2)$ and $f\in L^p(X,W;\mathbb C^2)$, the constant $C_p$ being independent of the choice of $W$ and of $f$. Then $\theta\geq\beta(p)$ for the function $\beta(p)$ given in \eqref{e:beta}.
\end{proposition}

\begin{proof}
Let $p>2$. Apply the proposed bound to the weight in Lemma \ref{lem:triangular-ap}, using the particular input in Lemma \ref{lem:sharp-high}. Estimating the characteristic from above and the square function norm from below gives $R^{\beta(p)}\lesssim_{p,\theta}R^\theta$. In the limit as $R$ tends to infinity this implies $\theta\geq\beta(p)$.

Suppose next that $1<p\leq2$ and let $0<\varepsilon<1/4$. For $0<x<1$ let us put
$$
 w_\varepsilon(x)=x^{(p-1)(1-\varepsilon)},\quad
 W_\varepsilon(x)=w_\varepsilon(x)I_2,\quad
 f_\varepsilon(x)=x^{-1+\varepsilon}e_1.
$$
For definiteness set $W_\varepsilon(0)=I_2$ and $f_\varepsilon(0)=0$. The expression under the matrix norm in \eqref{mw:ap} is almost everywhere a multiple of the identity, and its norm is $(w_\varepsilon(x)/w_\varepsilon(y))^{1/p}$. Let us consider first a dyadic interval with left endpoint zero. For such an interval $[0,b)\in\mathcal D$ we have
\begin{align*}
 &\frac1b\int_0^b w_\varepsilon(x)dx
 \Big(\frac1b\int_0^b w_\varepsilon(y)^{-1/(p-1)}dy\Big)^{p-1}\\
 =&\frac{b^{(p-1)(1-\varepsilon)}}{p-(p-1)\varepsilon}
 \Big(\frac{b^{-1+\varepsilon}}{\varepsilon}\Big)^{p-1}
 =\frac{\varepsilon^{-(p-1)}}{p-(p-1)\varepsilon}.
\end{align*}
Consider now a dyadic interval $[a,a+b)$ with positive left endpoint. Since that endpoint is a multiple of the length we have $a\geq b$. By monotonicity the product cannot exceed $w_\varepsilon(a+b)/w_\varepsilon(a)\leq2^{p-1}$, using the continuous extension at $1$. This and the calculation at the origin show that
$$
 [W_\varepsilon]_{A_p(X;\mathbb C^2)}\asymp_p\varepsilon^{-(p-1)}.
$$
The weighted and unweighted norms of this function are related by
\begin{align*}
 \|f_\varepsilon\|_{L^p(X,W_\varepsilon;\mathbb C^2)}^p
 =&\int_0^1 x^{p(-1+\varepsilon)+(p-1)(1-\varepsilon)}dx\\
 =&\int_0^1 x^{-1+\varepsilon}dx=\varepsilon^{-1}
 =\|f_\varepsilon\|_{L^1(X;\mathbb C^2)}.
\end{align*}

Fix $b=2^{-j}$ and take $x\in[b/2,b)$. On the right half of $[0,b)$ the Haar projection is the average over this half minus the average over the full interval. The last inequality follows by comparing the value of the decreasing power function at the given point with its value at the midpoint. Thus
\begin{align*}
 |Q_bf_\varepsilon(x)|
 =&\Big|\frac2b\int_{b/2}^b y^{-1+\varepsilon}dy
 -\frac1b\int_0^b y^{-1+\varepsilon}dy\Big|\\
 =&\frac{2^{1-\varepsilon}-1}{\varepsilon}b^{-1+\varepsilon}
 \geq\frac{1-2^{\varepsilon-1}}{\varepsilon}x^{-1+\varepsilon}.
\end{align*}
Now each point of $(0,1)$ occurs in the right half of one and only one of the intervals under consideration. In view of $1-2^{\varepsilon-1}\geq1-2^{-3/4}$ we may discard all but the corresponding summand in \eqref{eq:haar} and obtain
$$
 S_{W_\varepsilon}^{\mathcal D}f_\varepsilon(x)
 \gtrsim\varepsilon^{-1}|W_\varepsilon^{1/p}(x)f_\varepsilon(x)|.
$$
We have the same inequality for the norms. Substituting in the hypothesis and dividing out the norm of the test function gives, by our computation of the characteristic, $\varepsilon^{-1}\lesssim_{p,\theta}\varepsilon^{-(p-1)\theta}$. Letting $\varepsilon\to0$ forces $\theta\geq1/(p-1)$.
\end{proof}

In the proposition it suffices to assume the estimate for bounded functions. In Lemma \ref{lem:sharp-high} we approximate $f$ by retaining only the stopping intervals in $\mathcal E_k$ with $k\leq N$. By dominated convergence, these bounded simple functions converge to $f$ in both $L^1(X;\mathbb C^2)$ and $L^p(X,W;\mathbb C^2)$. For the scalar example, let $f_{\varepsilon,M}=f_\varepsilon\mathbf1_{\{|f_\varepsilon|\leq M\}}$ with $M\geq1$. In this case
\begin{align*}
 \|f_\varepsilon-f_{\varepsilon,M}\|_{L^p(X,W_\varepsilon;\mathbb C^2)}^p
 =&\|f_\varepsilon-f_{\varepsilon,M}\|_{L^1(X;\mathbb C^2)}\\
 =&\int_0^{M^{-1/(1-\varepsilon)}}x^{-1+\varepsilon}dx
 =\varepsilon^{-1}M^{-\varepsilon/(1-\varepsilon)}.
\end{align*}
In both examples convergence in $L^1$ implies convergence of all the Haar coefficients, since each $h_I$ is bounded. Applying Fatou's lemma first to the series in \eqref{eq:haar} and then to the integral on $X$, we obtain the estimate for the original test functions.

By the identity for the vertical square function and the lower bound for the conical square function in terms of \eqref{eq:haar}, the sharpness assertion of Theorem \ref{thm:scale} follows for either choice of $\nu$ and every fixed aperture.

\

\section{Reproducing formulas and reverse estimates}\label{sec:lower}

In the proof of Theorem \ref{thm:lower} we use \eqref{eq:repro} on $L^2(X)$ without assuming that the projection is bounded in the weighted norm. By duality we first obtain a bounded operator on $Y$. We then show that it coincides with $I-P$ on the dense subspace $Y\cap L^2(X;\mathbb C^m)$.

For inhomogeneous reproducing formulas associated with para-accretive functions, see Yang \cite{Y2005}. On spaces of homogeneous type, He, Liu, Yang and Yuan \cite{HLYY2019} used approximations of the identity with exponential decay to construct both continuous and discrete reproducing formulas.

The denominator in \eqref{eq:conical} is chosen so that integration over the vertices gives one. Indeed, since $y\in B(x,at)$ if and only if $x\in B(y,at)$, we have
\begin{equation}\label{eq:vertex}
 \int_X\frac{\mathbf1_{B(x,at)}(y)}{V(y,at)}d\mu(x)
 =\frac{\mu(B(y,at))}{V(y,at)}=1,\quad \forall y\in X,\ t>0.
\end{equation}

\begin{proof}[Proof of Theorem \ref{thm:lower}]
Choose positive constants $C$ and $\widetilde C$ in the upper bounds for $Y$ and $Y^*$, respectively. For the vertical square function we use the space $\mathcal H=L^2(d\nu;H^m)$ and put
$$
 Jf(x)(t)=W^{1/p}(x)Q_tf(x),\quad
 \widetilde Jh(x)(t)=W^{-1/p}(x)\widetilde Q_th(x).
$$
In the conical case we let $\mathcal H=L^2(d\mu d\nu;H^m)$ and put
$$
 Jf(x)(y,t)=\frac{\mathbf1_{B(x,at)}(y)}{V(y,at)^{1/2}}W^{1/p}(x)Q_tf(y).
$$
We define $\widetilde Jh$ by the same formula with $W^{-1/p}(x)\widetilde Q_th(y)$ in place of $W^{1/p}(x)Q_tf(y)$. In both cases we have $\|Jf(x)\|_{\mathcal H}=\mathcal S_{Q,W}f(x)$ and $\|\widetilde Jh(x)\|_{\mathcal H}=\mathcal S_{\widetilde Q,W^{-1/(p-1)}}h(x)$.

We recall the simple density argument. Fix $o\in X$. Then $f\mathbf1_{B(o,j)\cap\{|f|\leq j\}}$ belongs to $Y\cap L^2(X;\mathbb C^m)$ and converges to $f$ in $Y$ by dominated convergence applied to the restrictions of $|W^{1/p}f|^p$ to the discarded sets. For $Y^*$ one argues in the same way with $|W^{-1/p}h|^{p'}$. It follows from the upper estimates that there are unique bounded extensions
$$
 J:Y\longrightarrow L^p(X;\mathcal H),\quad
 \widetilde J:Y^*\longrightarrow L^{p'}(X;\mathcal H)
$$
of norms not exceeding $C$ and $\widetilde C$, respectively. On each of the two weighted spaces we define the corresponding square function almost everywhere by taking the Hilbert space norm of the image.

Fix $f\in Y$. Consider on $Y^*$ the conjugate-linear form defined by
$$
 \langle Df,h\rangle=\frac1c\int_X\langle Jf(x),\widetilde Jh(x)\rangle_{\mathcal H}d\mu(x).
$$
Indeed, H\"older's inequality together with the second upper estimate shows that the norm of this functional does not exceed $|c|^{-1}\|Jf\|_{L^p(X;\mathcal H)}\widetilde C$. Now $Y$ is isometric to $L^p(X;\mathbb C^m)$ and so is reflexive. The element representing the functional is unique and depends linearly on the original function. We have thus defined a bounded linear operator $D$ on $Y$ with
\begin{equation}\label{eq:dualbound}
 \|Df\|_{p,W}\leq\frac{\widetilde C}{|c|}\|\mathcal S_{Q,W}f\|_p.
\end{equation}

Suppose now that $f\in Y$ and $h\in Y^*$ lie also in $L^2(X;\mathbb C^m)$. Before evaluating the pairing we check absolute integrability. For either square function, expanding the pairing and integrating the absolute value of the inner product in $H^m$ gives at most
$$
 \int_X\|Jf(x)\|_{\mathcal H}\|\widetilde Jh(x)\|_{\mathcal H}d\mu(x)
 \leq C\widetilde C\|f\|_{p,W}\|h\|_{Y^*}
$$
by Cauchy--Schwarz at a fixed vertex and H\"older's inequality upon integration in that vertex. Fubini's theorem thus applies. For $u,v\in H^m$ we have $\langle W^{1/p}(x)u,W^{-1/p}(x)v\rangle=\langle u,v\rangle$ because $W^{1/p}(x)$ is self-adjoint. In the area integral the integration in $x$ contributes the factor one by \eqref{eq:vertex}. In either case, applying \eqref{eq:repro} coordinate by coordinate now yields
\begin{align*}
 c\langle Df,h\rangle
 =&\int\langle Q_tf,\widetilde Q_th\rangle_{L^2(X;H^m)}d\nu(t)\\
 =&c\langle(I-P)f,h\rangle_{L^2(X;\mathbb C^m)}.
\end{align*}

To deduce an almost everywhere identity for $Df$, let
$$
 E_j=B(o,j)\cap\{x:\|W^{1/p}(x)\|+\|W^{-1/p}(x)\|\leq j\}.
$$
For on $E_j$ we have $|Df|\leq j|W^{1/p} Df|$ and hence $Df$ is integrable there. We have used finiteness of the measure, which gives also the integrability of the first entry of the last inner product. Now the indicator of a measurable subset of $E_j$ times any coordinate vector is in $Y^*\cap L^2(X;\mathbb C^m)$. Testing with these vectors shows that $Df=(I-P)f$ almost everywhere on $E_j$. The sets $E_j$ exhaust $X$ up to a null set. It follows that $Pf=f-Df$ belongs to $Y\cap L^2(X;\mathbb C^m)$ whenever $f$ does. On this intersection we can apply the projection twice to obtain $(I-D)^2=I-D$. By density, $I-D$ is the unique bounded projection extending $P$ to $Y$.

The assumption $Q_tP=0$ for almost every $t$ yields $Jf=J(I-P)f$ on the dense intersection and hence on $Y$ by continuity. We combine \eqref{eq:dualbound} with the upper bound for $J$ to find
$$
 \frac{|c|}{\widetilde C}\|(I-P)f\|_{p,W}
 \leq\|\mathcal S_{Q,W}f\|_p\leq C\|(I-P)f\|_{p,W}.
$$
We have proved \eqref{eq:two}. Note that $\|P\|_{\mathcal B(Y)}\leq1+C\widetilde C/|c|$ by the estimate of the complementary projection. With the original upper bound this gives one inequality. For the other we need only decompose $f=Pf+(I-P)f$ and apply the first of the preceding inequalities to bound the norm of the second term. This proves \eqref{eq:full}.
\end{proof}

For the application we have in mind let $L$ be a nonnegative self-adjoint operator on $L^2(X)$, with spectral resolution $E_L$. Write $P_0=E_L(\{0\})$. All the multipliers we shall use vanish on $\ker L$, and we need verify the reproducing formula only at positive spectral values.

\begin{corollary}\label{cor:semigroup}
For some $k>0$ let $\psi$ be a bounded Borel function on $[0,\infty)$ with $\psi(0)=0$. Assume the kernel of $Q_t=\psi(t^kL)$ satisfies \eqref{eq:qsize} and \eqref{eq:qsmooth}, and impose the following condition in the case $d\nu(t)=dt/t$.
$$
 0<c=\frac1k\int_0^\infty|\psi(s)|^2\frac{ds}{s}<\infty.
$$
For counting measure on the dyadic scales, we require in place of this integral condition that the following sum have the same value $0<c<\infty$ throughout the positive spectrum,
$$
 \sum_{j\in\mathbb Z}|\psi(2^{-jk}\lambda)|^2=c,\quad
 \forall\lambda\in\operatorname{spec}(L)\cap(0,\infty).
$$
Under either assumption, whenever $1<p<\infty$, $W\in A_p(X;\mathbb C^m)$ and $a>0$, the spectral projection $P_0$ has a bounded extension to a projection on $Y$. Moreover,
$$
 \|G_{Q,W}f\|_p\asymp\|(I-P_0)f\|_{p,W}
 \asymp\|S^a_{Q,W}f\|_p,\quad \forall f\in Y.
$$
\end{corollary}

\begin{proof}
At a point $\lambda>0$ of the spectrum we integrate $|\psi(t^k\lambda)|^2$ against $d\nu(t)$. The answer is $c$. This is the hypothesis in the discrete case, and in the continuous case follows on putting $s=t^k\lambda$. At the point $\lambda=0$ the answer is zero. For $h\in L^2(X)$ apply the spectral theorem and interchange the integrations using Tonelli's theorem for the positive measure $d\langle E_L(\lambda)h,h\rangle$. We obtain
\begin{align*}
 \int\|Q_th\|_2^2 d\nu(t)
 =&\int_{[0,\infty)}\int|\psi(t^k\lambda)|^2d\nu(t)d\langle E_L(\lambda)h,h\rangle\\
 =&c\|(I-P_0)h\|_2^2.
\end{align*}
This proves more than the estimate \eqref{eq:energy}. Indeed, polarization gives the identity \eqref{eq:repro} with $\widetilde Q=Q$ and $P=P_0$. Moreover Lemma \ref{lem:directions} gives $W^{-1/(p-1)}\in A_{p'}$, so Theorem \ref{thm:scale} provides the required upper estimates on $Y$ and $Y^*$. As $Q_tP_0=\psi(0)P_0=0$, Theorem \ref{thm:lower} now applies.
\end{proof}

We record the two multipliers used in the next section. For $k=2$, the choices $\psi(s)=se^{-s}$ and $\psi(s)=\sqrt{s}e^{-\sqrt{s}}$ yield the heat and Poisson families $t^2Le^{-t^2L}$ and $t\sqrt L e^{-t\sqrt L}$, respectively. For continuous scales the corresponding values of $c$ are
$$
 \frac12\int_0^\infty se^{-2s}ds=\frac18,\quad
 \frac12\int_0^\infty e^{-2\sqrt{s}}ds=\int_0^\infty u e^{-2u}du=\frac14.
$$
Both families have spatial scale $t$. For $t>0$, the bounds $\lambda e^{-t^2\lambda}\leq1/(et^2)$ and $\sqrt\lambda e^{-t\sqrt\lambda}\leq1/(et)$ for $\lambda\geq0$ imply that the ranges of $e^{-t^2L}$ and $e^{-t\sqrt L}$ lie in the domains of $L$ and $\sqrt L$, respectively.

\

\section{Applications}\label{ex:section}

We give two applications. In $\mathbb R^n$ we shall see that for each of the Fourier multipliers below one obtains equivalent norms by using the vertical square function, the area integral or the Littlewood--Paley $g^*_\lambda$-function. In the case of the unit sphere the area integrals give an estimate for the norm of the boundary function with its mean subtracted. To obtain the full norm we add the norm of the mean. In both applications $1<p<\infty$ and $W\in A_p(X;\mathbb C^m)$.

\subsection{Euclidean square functions}\label{ex:frequency-subsec}

Take $n\geq1$ and $a>0$. With Lebesgue measure on $\mathbb R^n$, let $L=-\Delta$ be the usual nonnegative self-adjoint operator in $L^2(\mathbb R^n)$ with domain $H^2(\mathbb R^n)$. For a function $h$ of Schwartz class we write
$$
 \widehat h(\xi)=\int_{\mathbb R^n}h(x)e^{-{\rm i}x\cdot\xi}dx,\quad
 h(x)=(2\pi)^{-n}\int_{\mathbb R^n}\widehat h(\xi)e^{{\rm i}x\cdot\xi}d\xi.
$$
We shall use the fact that $L$ has multiplier $|\xi|^2$. As its zero set has Lebesgue measure zero, we have $\ker L=\{0\}$ and the term involving $P_0$ in Corollary \ref{cor:semigroup} disappears.

For the convolution operators below we need only check that
\begin{equation}\label{ex:poisson-bound}
 \|\nabla^\ell q_t(z)\|\lesssim\frac{t}{(t+|z|)^{n+1+\ell}},\quad \ell=0,1.
\end{equation}
As usual $\nabla^0q_t=q_t$ is the kernel with values in $H$, and $\nabla q_t$ its gradient in $H^n$. Indeed, if $|v|\leq(t+|z|)/2$, then by the triangle inequality $t+|z+\theta v|\geq(t+|z|)/2$ whenever $0\leq\theta\leq1$. Hence
\begin{align*}
 \|q_t(z+v)-q_t(z)\|_H
 \leq& |v|\int_0^1\|\nabla q_t(z+\theta v)\|_{H^n}d\theta\\
 \lesssim&\frac{t}{(t+|z|)^{n+1}}\frac{|v|}{t+|z|}.
\end{align*}
Put $z=x-y$. Use the preceding inequality at this point with increment $v$ and at its negative with increment $-v$. This gives the two estimates in \eqref{eq:qsmooth}. Thus \eqref{ex:poisson-bound} yields \eqref{eq:qsize} and \eqref{eq:qsmooth} with $\epsilon=\delta=1$.

We shall need one further consequence of \eqref{ex:poisson-bound}. In passing to the weighted space we may continue to work with convolutions. To verify this, take the scalar kernel $t/(t+|x-y|)^{n+1}$, which satisfies \eqref{eq:qsize}, and apply the proof of Lemma \ref{lem:extension} concerning absolute convergence at $(x,t)=(0,1)$. This gives
$$
 \int_{\mathbb R^n}\frac{|f(y)|}{(1+|y|)^{n+1}}dy\lesssim_{n,p,W}\|f\|_{p,W}.
$$
If $E\subseteq\mathbb R^n\times(0,\infty)$ is compact, then $t+|x-y|\gtrsim_E 1+|y|$ whenever $(x,t)\in E$. Consequently, for $f_j\to f$ in $Y$,
$$
 \sup_{(x,t)\in E}\|(q_t*f_j)(x)-(q_t*f)(x)\|_{H^m}
 \lesssim_{E,n,p,W,Q}\|f_j-f\|_{p,W}\to0.
$$
The supremum is over the scales in question and $Q$ enters only through \eqref{ex:poisson-bound}. With bounded approximants of bounded support this proves that the extension in Lemma \ref{lem:extension} is given by convolution.

We begin with the homogeneous dyadic decomposition for matrix-weighted Triebel--Lizorkin spaces \cite{BHYY2025-1,BYYZ2026,WYZ2024}.

Bu, Hyt\"onen, Yang and Yuan used their sharp estimates for almost diagonal operators \cite{BHYY2025-2} to obtain characterizations in terms of molecules and wavelets \cite{BHYY2024-3}. We deal with the case of smoothness zero and sequence exponent two, using the partition of unity below for both the vertical and the conical norms.

\begin{corollary}\label{ex:euclid}
Suppose the real-valued function $\eta\in C_c^\infty((1/2,2))$ has the property that
$$
 \sum_{j\in\mathbb Z}|\eta(2^{-j}s)|^2=1,\quad \forall s>0.
$$
Extend $\eta$ by zero off $(1/2,2)$. If $Q_{2^{-j}}=\eta(2^{-j}\sqrt L)$ and the dyadic scales are given counting measure, then for $f\in L^p(\mathbb R^n,W;\mathbb C^m)$,
\begin{equation}\label{ex:euclid-norm}
 \|G_{Q,W}f\|_{L^p(\mathbb R^n)}
 \asymp\|f\|_{L^p(\mathbb R^n,W;\mathbb C^m)}
 \asymp\|S^a_{Q,W}f\|_{L^p(\mathbb R^n)}.
\end{equation}
\end{corollary}

\begin{proof}
For instance one may choose $\eta$ as follows. Start with a real $h\in C_c^\infty((1/2,2))$, positive on $[3/4,3/2]$. We divide $h(s)$ by $(\sum_j|h(2^{-j}s)|^2)^{1/2}$. The sum is locally finite on $(0,\infty)$. To see that the denominator never vanishes, double or halve the argument until it lies in $[3/4,3/2]$. The denominator itself does not change in this process, as is seen by shifting the index under $s\mapsto2s$. This last observation gives the normalization as well.

Given $\eta$, set $\widehat\varphi(\xi)=\eta(|\xi|)$. Then $Q_t$ is convolution at scale $t=2^{-j}$ with the kernel $\varphi_t(z)=t^{-n}\varphi(z/t)$. Since $\varphi$ is a Schwartz function, we have
$$
 |\nabla^\ell\varphi_t(z)|\lesssim_{n,\eta} t^{-n-\ell}(1+|z|/t)^{-n-1-\ell},\quad \ell=0,1,
$$
which proves \eqref{ex:poisson-bound}. Take $k=2$ and $\psi(s)=\eta(\sqrt{s})$ in the dyadic part of Corollary \ref{cor:semigroup}. For each $\lambda>0$, we have
$$
 \sum_{j\in\mathbb Z}|\psi(2^{-2j}\lambda)|^2
 =\sum_{j\in\mathbb Z}|\eta(2^{-j}\sqrt\lambda)|^2=1.
$$
Since $P_0=0$, we obtain \eqref{ex:euclid-norm}.
\end{proof}

In this case the vertical square function is given by
$$
 G_{Q,W}f(x)^2=\sum_{j\in\mathbb Z}|W^{1/p}(x)(\varphi_{2^{-j}}*f)(x)|^2.
$$
The normalization of the multiplier gives (T1) in \cite[Definition 2.18]{WYZ2024}, and (T2) follows from $\supp\widehat\varphi\subseteq\{\xi:1/2<|\xi|<2\}$ and $2<\pi$. In particular the vertical norm in \eqref{ex:euclid-norm} is the homogeneous Triebel--Lizorkin norm of smoothness zero with sequence exponent two. The corresponding characterization is due to Frazier and Roudenko \cite[Theorem 1.3]{FR2021}. See also Wang, Yang and Zhang \cite[Lemma 2.25]{WYZ2024}, who treated the area integral of aperture $a=1$ in \cite[Theorem 3.11]{WYZ2024}.

Take $d\nu(t)=dt/t$ in the next three corollaries. We consider first the time derivative of the Poisson extension. It will be convenient to deal with the first derivatives in the space variables at the same time, since they occur in the Lusin area integral below.

\begin{corollary}\label{ex:poisson}
The family $Q_t=t\sqrt L e^{-t\sqrt L}$ satisfies the two norm estimates of \eqref{ex:euclid-norm}.
\end{corollary}

\begin{proof}
For $P_t(z)=c_nt(t^2+|z|^2)^{-(n+1)/2}$ take $c_n$ such that $\int_{\mathbb R^n}P_t(z)dz=1$. Clearly $\widehat P_t(\xi)=\widehat P_1(t\xi)$ stays bounded and tends to one as $t\to0$. Now $P_t$ is harmonic in $(z,t)$ and so, on transforming in $z$, we have $\partial_t^2\widehat P_t(\xi)=|\xi|^2\widehat P_t(\xi)$. The differentiations are legitimate by the bound $C(1+|z|)^{-n-1}$ on both time derivatives locally for positive times. We get $e^{-t|\xi|}$ and hence for $Q_t$ the kernel $-t\partial_tP_t$.

We will need the spatial derivatives of the Poisson kernel as well. Denoting $D=t^2+|z|^2$, we have
$$
 -t\partial_tP_t(z)=c_nt(nt^2-|z|^2)D^{-(n+3)/2}
$$
and
$$
 t\partial_{z_i}P_t(z)=-c_n(n+1)t^2z_iD^{-(n+3)/2},\quad 1\leq i\leq n.
$$
The two numerators are bounded in modulus by $C_ntD$ and their spatial gradients by $C_ntD^{1/2}$. As $|\nabla D|\leq2D^{1/2}$ and $D^{1/2}\asymp t+|z|$, we get \eqref{ex:poisson-bound} by the product rule. For the time derivative we apply Corollary \ref{cor:semigroup} with $k=2$ and $\psi(s)=\sqrt{s}e^{-\sqrt{s}}$. The normalizing constant found there is $c=1/4$.
\end{proof}

For the heat kernel, time $s$ corresponds to spatial scale $\sqrt{s}$. See \cite[Section 2]{AHM2012}. Since the cone has cross sections of radius $at$, we use $s=t^2$.

\begin{corollary}\label{ex:heat}
The heat family $Q_t=t^2L e^{-t^2L}$ satisfies \eqref{ex:euclid-norm}.
\end{corollary}

\begin{proof}
The action of $-t^2\Delta$ on the Gaussian $H_{t^2}(z)=(4\pi t^2)^{-n/2}e^{-|z|^2/(4t^2)}$ gives
$$
 q_t(z)=\Big(\frac n2-\frac{|z|^2}{4t^2}\Big)H_{t^2}(z).
$$
Write $u=|z|/t$. By Gaussian decay we obtain, for $\ell=0,1$,
$$
 |\nabla^\ell q_t(z)|\lesssim_n t^{-n-\ell}(1+u)^3e^{-u^2/4}
 \lesssim_n\frac{t}{(t+|z|)^{n+1+\ell}}.
$$
We have proved \eqref{ex:poisson-bound}. Corollary \ref{cor:semigroup} with $k=2$ and $\psi(s)=se^{-s}$ now yields the assertion, with normalizing constant $c=1/8$.
\end{proof}

Using all the first derivatives of the Poisson extension, in time as well as space, gives the Lusin area integral. See \cite{MZ1938,S1970}.

\begin{corollary}\label{ex:lusin}
For $Q_tf=t\nabla_{y,t}(e^{-t\sqrt L}f)$, where $H=\mathbb C^{n+1}$ carries the Euclidean norm, we have \eqref{ex:euclid-norm}.
\end{corollary}

\begin{proof}
In proving Corollary \ref{ex:poisson} we verified \eqref{ex:poisson-bound} for every component of the kernel. The Fourier multiplier is $te^{-t|\xi|}({\rm i}\xi,-|\xi|)$. The squared moduli of the spatial components add up to that of the time component, whence for $\xi\ne0$,
$$
 \int_0^\infty t^2e^{-2t|\xi|}(|\xi|^2+|\xi|^2)\frac{dt}{t}
 =2\int_0^\infty se^{-2s}ds=\frac12.
$$
The value of the integral is independent of the frequency off the origin. Thus Plancherel's theorem and Tonelli's theorem show that the integral in \eqref{eq:energy} is half the squared norm of the input. Polarizing, we obtain \eqref{eq:repro} with $\widetilde Q=Q$, $c=1/2$ and $P=0$. We conclude by Theorems \ref{thm:scale} and \ref{thm:lower}.
\end{proof}

Set $u(y,t)=(P_t*f)(y)$ and $\partial_{n+1}=\partial_t$. For bounded data of bounded support we may differentiate under the integral. The same formulas follow for general data by truncation, since the earlier estimates give locally uniform convergence of the Poisson integrals together with the first derivatives. As $V(y,at)=\omega_n a^nt^n$, where $\omega_n=|B(0,1)|$, it follows from \eqref{eq:conical} that
$$
 S^a_{Q,W}f(x)^2=\frac1{\omega_n a^n}
 \int_0^\infty\int_{|x-y|<at}\sum_{i=1}^{n+1}|W^{1/p}(x)\partial_i u(y,t)|^2t^{1-n}dy dt.
$$

\subsection{The \texorpdfstring{$g^*_\lambda$}{g-star} function}

There is another way of measuring the contribution of $y$ to the square function at $x$. We integrate over all of space, inserting a factor which decreases as $|x-y|/t$ increases. We refer to Muckenhoupt and Wheeden \cite{MW1974} for the scalar weighted case. For each family in Corollaries \ref{ex:euclid}--\ref{ex:lusin} keep the same scale measure $\nu$ and put
$$
 g^*_{\lambda,Q,W}f(x)^2
 =\int\int_{\mathbb R^n}\Big(1+\frac{|x-y|}{t}\Big)^{-\lambda n}
 \|W^{1/p}(x)Q_tf(y)\|_{H^m}^2\frac{dy}{t^n}d\nu(t).
$$

For the dyadic decomposition above we can also express the restriction on the power in the notation of Wang, Yang and Zhang \cite[Theorem 3.14]{WYZ2024}. In their characterization of matrix-weighted Triebel--Lizorkin spaces with sequence exponent two, the power is $2n\lambda_0$ and the admissible range of $\lambda_0$ depends on the doubling exponent of the weight. The next corollary gives a common range at smoothness zero. One may take any parameter greater than one for all $W$.

\begin{corollary}\label{ex:star}
Suppose $\lambda>2$. Then for each of the four families,
$$
 \|g^*_{\lambda,Q,W}f\|_{L^p(\mathbb R^n)}
 \asymp\|f\|_{L^p(\mathbb R^n,W;\mathbb C^m)},\quad \forall f\in L^p(\mathbb R^n,W;\mathbb C^m).
$$
The implicit constant in the upper estimate depends on $W$ at most through the factor $[W]_{A_p}^{\beta(p)}$, where $\beta(p)$ is the exponent in \eqref{e:beta}.
\end{corollary}

\begin{proof}
Putting $y=x+tu$ we obtain a vertical square function at $x$ for operators into $H_\star=L^2(\mathbb R^n,du;H)$. In fact, write $w(u)=(1+|u|)^{-\lambda n/2}$, take $H=\mathbb C$ or $H=\mathbb C^{n+1}$ according as we have a scalar kernel or a gradient, and put
$$
 R_th(x)(u)=w(u)Q_th(x+tu),\quad k_t(x,z)(u)=w(u)q_t(x-z+tu).
$$
For bounded data of bounded support the substitution yields
$$
 g^*_{\lambda,Q,W}f(x)^2=\int\|W^{1/p}(x)R_tf(x)\|_{H_\star^m}^2d\nu(t)=G_{R,W}f(x)^2.
$$
By Tonelli's theorem and the translation invariance of Lebesgue measure, we have
\begin{align*}
 \int\|R_th\|_{L^2(\mathbb R^n;H_\star)}^2d\nu(t)
 =&\int\int_{\mathbb R^n} w(u)^2\|Q_th(\cdot+tu)\|_{L^2(\mathbb R^n;H)}^2du d\nu(t)\\
 =&\|w\|_2^2\int\|Q_th\|_{L^2(\mathbb R^n;H)}^2d\nu(t).
\end{align*}
Since $w\in L^2(\mathbb R^n)$, the quadratic estimate for the original operators implies that \eqref{eq:energy} holds for $R$.

To estimate the kernel, let $v=(x-z)/t$, $D=t+|x-z|$ and $b=\min\{\lambda n/2,n+1\}$. Since $\lambda>2$, we have $b>n$. It follows from \eqref{ex:poisson-bound} that for $\ell=0,1$,
\begin{align*}
 &\int_{\mathbb R^n}w(u)^2\|\nabla^\ell q_t(x-z+tu)\|^2du\\
 &\quad\lesssim t^{-2n-2\ell}\int_{\mathbb R^n}
 (1+|u|)^{-\lambda n}(1+|v+u|)^{-2(n+1)}du\\
 &\quad\lesssim t^{-2n-2\ell}(t/D)^{2b}.
\end{align*}
To verify the last inequality, integrate the second factor on $|u|\geq|v|/2$ after majorizing the first by $C(1+|v|)^{-\lambda n}$. On the complementary set use $|v+u|\geq|v|/2$ to majorize the second factor by $C(1+|v|)^{-2(n+1)}$ and integrate the first one. The last estimate follows from $1+|v|=D/t$. If $\ell=0$, the square root of the estimate is integrable with respect to $z$ by $b>n$. This proves Bochner integrability of $k_t(x,\cdot)$ with values in $H_\star$. It follows by Fubini that $R_th(x)$ is given by $\int k_t(x,z)h(z)dz$ for all bounded $h$ of bounded support.

Let $|\eta|\leq D/2$. At every point $x+\theta\eta$ of the segment, with $0\leq\theta\leq1$, we have $t+|x-z+\theta\eta|\geq D/2$. By Minkowski's inequality the integral of the gradient along this segment gives the estimate below with the factor $|\eta|/t$. Estimating the two endpoint values separately gives the same estimate with this factor replaced by one. Taking the smaller bound, we obtain for $0<\gamma<\min\{1,b-n\}$,
\begin{align*}
 \|k_t(x+\eta,z)-k_t(x,z)\|_{H_\star}
 \lesssim& t^{-n}(t/D)^b\min\{1,|\eta|/t\}\\
 \leq& D^{-n}(t/D)^{b-n-\gamma}(|\eta|/D)^\gamma.
\end{align*}
An increment $\eta$ in $z$ gives the same difference as an increment $-\eta$ in $x$. This proves \eqref{eq:qsize} and \eqref{eq:qsmooth} with $\epsilon=b-n-\gamma$ and $\delta=\gamma$.

We can now apply the vertical estimate in Theorem \ref{thm:scale} to $R$. For $f\in L^p(\mathbb R^n,W;\mathbb C^m)$, choose bounded functions $f_j$ of bounded support converging to $f$ in the weighted norm. By local uniform convergence, $Q_tf_j(x+tu)$ tends to $Q_tf(x+tu)$. Applying Fatou's lemma first in $(u,t)$ and then in $x$, we obtain the upper bound for $f$.

To prove the reverse inequality, we restrict the integral to $|x-y|<t$. Since the scalar weight is at least $2^{-\lambda n}$ on this set, we have
$$
 g^*_{\lambda,Q,W}f(x)^2\geq 2^{-\lambda n}\omega_n S^1_{Q,W}f(x)^2.
$$
We conclude by using the lower inequality in \eqref{ex:euclid-norm} for aperture $a=1$.
\end{proof}

In the case $p=2$ consider the following example of a matrix weight taking noncommuting values.

\begin{example}\label{ex:weight}
Let $0<|\alpha|<n$ and set $w(x)=|x|^\alpha$ away from the origin, with $w(0)=1$. Fix a ball $B=B(x_0,r)$. If $|x_0|\geq2r$, then $w(x)\asymp_\alpha|x_0|^\alpha$ on the ball. If $|x_0|<2r$, then $B\subset B(0,3r)$ and integration in polar coordinates gives
$$
 \langle w^{\pm1}\rangle_B\leq\frac{n(3r)^{n\pm\alpha}}{(n\pm\alpha)r^n}.
$$
In both cases $\langle w\rangle_B\langle w^{-1}\rangle_B$ is bounded independently of $B$. It follows that $w\in A_2(\mathbb R^n)$.

Set $W(0)=I$ and, for $x\ne0$, define
$$
 U=\begin{pmatrix}1&1\\0&1\end{pmatrix},\quad
 W(x)=U^*\operatorname{diag}(w(x),1)U
     =\begin{pmatrix}w(x)&w(x)\\w(x)&w(x)+1\end{pmatrix}.
$$
Then $W(x)$ is positive definite and $W^{-1}=U^{-1}\operatorname{diag}(w^{-1},1)(U^*)^{-1}$ almost everywhere. Let $\operatorname{tr}$ denote the unnormalized trace and put $\|T\|_{\mathrm{HS}}^2=\operatorname{tr}(T^*T)$. By the cyclicity of the trace, we have
\begin{align*}
 \frac1{|B|^2}\int_B\int_B\|W^{1/2}(x)W^{-1/2}(y)\|_{\mathrm{HS}}^2dy dx
 =&\operatorname{tr}\big(\langle W\rangle_B\langle W^{-1}\rangle_B\big)\\
 =&1+\langle w\rangle_B\langle w^{-1}\rangle_B.
\end{align*}
Since the operator norm is bounded by the Hilbert--Schmidt norm, it follows from \eqref{mw:ap} that $[W]_{A_2(\mathbb R^n;\mathbb C^2)}\leq1+[w]_{A_2(\mathbb R^n)}$. For nonzero $x,y$, direct multiplication gives
$$
 W(x)W(y)-W(y)W(x)=(w(x)-w(y))\begin{pmatrix}0&1\\-1&0\end{pmatrix}.
$$
Thus for two nonzero points with $|x|\ne|y|$ the commutator is nonzero.
\end{example}

\subsection{Area integrals on the complex unit ball}\label{ball:sec}

For scalar $A_2$ weights, Petermichl and Wick \cite[Theorems 1.1 and 1.2]{PW2007} estimated the invariant area integral in terms of the Poisson--Szeg\H{o} extensions of the weight and its reciprocal. Pang, Wang, Xu and Zhang \cite[Theorem 1.1 and Corollary 1.2]{PWXZ2026} obtained two-sided estimates in terms of averages over balls on the sphere. We prove a matrix-weighted analogue of these estimates. In the reverse inequality we estimate the weighted norm of the boundary function after subtracting its mean, assuming only that the function is integrable.

\subsubsection{The Poisson--Szeg\H{o} kernel and the upper estimates}

Let $\mathbb B$ be the unit ball in $\mathbb C^n$, where $n\geq1$, and let $\mathbb S=\partial\mathbb B$. We normalize volume $v$ on $\mathbb B$ and surface measure $\sigma$ on $\mathbb S$ to have total mass one. We equip $\mathbb S$ with the distance $d(\xi,\eta)=|1-\langle\xi,\eta\rangle|^{1/2}$. By \cite[(2.1)]{PWXZ2026} and the finite diameter of $\mathbb S$, we obtain
$$
 V(\xi,s)=\sigma(B(\xi,s))\asymp_n\min\{s^{2n},1\},\quad \forall \xi\in\mathbb S,\ s>0.
$$

Suppose $W\in A_p(\mathbb S;\mathbb C^m)$ and $1<p<\infty$. Denote the weighted space by $L^p(W)$, its norm by $\|f\|_{p,W}=\|W^{1/p}f\|_{L^p(\sigma;\mathbb C^m)}$ and the ordinary norm on the sphere by $\|\cdot\|_p$. Using $\mathbb S$ as the ball in Lemma \ref{lem:directions} shows that both $W$ and $W^{-1/(p-1)}$ are integrable. Thus $L^p(W)$ contains all constant functions. By $\big(W^{-1/(p-1)}\big)^{1/p'}=W^{-1/p}$ and H\"older's inequality,
$$
 \|f\|_1\leq\big\|\|W^{-1/p}\|_{\mathcal B(\mathbb C^m)}\big\|_{p'}\|f\|_{p,W}.
$$

For $z\in\mathbb B$, write $\delta=\delta(z)=1-|z|^2$ and $d\lambda(z)=\delta^{-n-1}dv(z)$. The Kor\'anyi region of aperture $a>1$ with vertex $\zeta\in\mathbb S$ is defined by
$$
 D_a(\zeta)=\{z\in\mathbb B:|1-\langle z,\zeta\rangle|<a\delta(z)\}.
$$
For boundary data $f\in L^1(\sigma;\mathbb C^m)$, let $P[f]$ denote the Poisson--Szeg\H{o} extension given by
$$
 P[f](z)=\int_{\mathbb S}P(z,\eta)f(\eta)d\sigma(\eta),\quad
 P(z,\eta)=\frac{\delta(z)^n}{|1-\langle z,\eta\rangle|^{2n}}.
$$
We use the notation $P_rf(\xi)=P[f](r\xi)$ and $f_0=P[f](0)=\int_{\mathbb S}f d\sigma$.

Consider the radial derivatives $R=\sum_{j=1}^n z_j\partial_{z_j}$ and $\bar R=\sum_{j=1}^n\bar z_j\partial_{\bar z_j}$. For $X=R,\bar R$ and $u\in C^1(\mathbb B;\mathbb C^m)$, define
$$
 S^X_{a,W^{1/p}}u(\zeta)^2=\int_{D_a(\zeta)}|W^{1/p}(\zeta)Xu(z)|^2\delta^{1-n}dv(z).
$$
We put $(S^{\rm rad}_{a,W^{1/p}}u)^2=(S^R_{a,W^{1/p}}u)^2+(S^{\bar R}_{a,W^{1/p}}u)^2$. In the normalization of \cite[(3.2)]{PWXZ2026}, the squared length of the invariant gradient is
$$
 |\widetilde\nabla u|_B^2=\frac{2\delta}{n+1}
 \Big[\sum_{j=1}^n\big(|\partial_{z_j}u|^2+|\partial_{\bar z_j}u|^2\big)-|Ru|^2-|\bar Ru|^2\Big].
$$
As in the radial area integrals, we keep the matrix at the vertex fixed when taking the invariant gradient. Thus the invariant area integral is given by
$$
 S^{\rm inv}_{a,W^{1/p}}u(\zeta)^2
 =\int_{D_a(\zeta)}|\widetilde\nabla(W^{1/p}(\zeta)u)(z)|_B^2d\lambda(z).
$$

Consider the angular section of $D_a(\zeta)$ at radius $r$. We shall see that it contains a ball and is contained in another, both of radii comparable to $\sqrt{1-r^2}$ in the metric $d$. Thus for $0<t<1$ we put $r=\sqrt{1-t^2}$ and define
$$
 Q_t^X f(\xi)=r^{n-1}t^2 XP[f](r\xi),\quad
 q_t^X(\xi,\eta)=r^{n-1}t^2(X_zP)(r\xi,\eta).
$$
For $t\geq1$, extend both the operator and its kernel by zero. The factor $r^{n-1}$ comes from the polar coordinate formula below. We estimate the kernels of $Q_t^X$ and $P_r$ together. We shall use the estimates for $P_r$ to obtain a bound uniform in $r$.

\begin{lemma}\label{lem:ballkernel}
Suppose $0<t<1$. Put $D=t+d(\xi,\eta)$ and $s=d(\eta,\eta')$. If $k_t(\xi,\eta)$ stands for $P(r\xi,\eta)$ or $q_t^X(\xi,\eta)$, then
$$
 |k_t(\xi,\eta)|\lesssim_n\frac{t^{2n}}{D^{4n}}
$$
and, for increments satisfying $s\leq D/2$,
$$
 |k_t(\xi,\eta)-k_t(\xi,\eta')|\lesssim_n
 \frac{t^{2n}}{D^{4n}}\frac{s}{D}.
$$
\end{lemma}

\begin{proof}
We put $q=d(\xi,\eta)$ and $H_\eta=1-r\langle\xi,\eta\rangle$. Since
$$
 1-r\leq |H_\eta|\leq 1-r+rq^2,\quad
 rq^2\leq |H_\eta|+1-r\leq2|H_\eta|,
$$
we deduce $|H_\eta|\asymp D^2$ when $r\geq1/2$. This is obvious for $r<1/2$. Note that
\begin{align*}
 t^2(R_zP)(r\xi,\eta)
 =&nP(r\xi,\eta)\Big(-r^2+t^2\frac{1-H_\eta}{H_\eta}\Big)\\
 =&nP(r\xi,\eta)\Big(\frac{t^2}{H_\eta}-1\Big).
\end{align*}
The identity for $\bar R$ is the conjugate one. Now $t^2\lesssim|H_\eta|$ by the comparison just proved. Thus the last expression in modulus is at most a constant times the Poisson kernel. The extra power of the radius in the definition of the differentiated kernels is at most one.

Write, as in \cite[Lemma 4.6(i)]{PWXZ2026}, $\eta'=\alpha\eta+v_\perp$ with $v_\perp\perp\eta$. Thus $|1-\alpha|=s^2$ and $|v_\perp|^2=1-|\alpha|^2\leq2s^2$. Similarly for $\xi$ the squared length of the component in $\eta^\perp$ is $1-|\langle\xi,\eta\rangle|^2\leq2q^2$. We conclude that
$$
 |H_{\eta'}-H_\eta|\leq s^2+2qs\lesssim sD.
$$
By $s\leq D/2$ we have $D/2\leq t+d(\xi,\eta')\leq3D/2$, hence $|H_{\eta'}|\asymp |H_\eta|\asymp D^2$. It follows that
$$
 \big||H_\eta|^{-2n}-|H_{\eta'}|^{-2n}\big|
 \lesssim_n D^{-4n-2}|H_\eta-H_{\eta'}|\lesssim_n D^{-4n}\frac{s}{D},
$$
$$
 t^2|H_\eta^{-1}-H_{\eta'}^{-1}|
 =\frac{t^2|H_\eta-H_{\eta'}|}{|H_\eta H_{\eta'}|}\lesssim\frac{s}{D}.
$$
Multiplying the first inequality by $t^{2n}$ gives the desired estimate for the Poisson kernel. In the formula for the radial derivative we apply this estimate to the Poisson kernel and the second inequality to the factor in parentheses.
\end{proof}

In applying Theorem \ref{thm:scale} to the radial area integrals, we need both inclusions for the angular sections. The inner inclusion supplies the quadratic estimate for the operators and the outer one reduces the upper bound to the conical estimate.

\begin{proposition}\label{ball:upper}
Given $a>1$, we have for every $f\in L^p(W)$
$$
 \|S^{\rm rad}_{a,W^{1/p}}P[f]\|_p\lesssim_{n,m,p,a} [W]_{A_p}^{\beta(p)}\|f-f_0\|_{p,W}.
$$
One may also use $\|f\|_{p,W}$ instead of $\|f-f_0\|_{p,W}$ on the right-hand side.
\end{proposition}

\begin{proof}
For $0<t<1$, let $E_t(\zeta)=\{\xi\in\mathbb S:r\xi\in D_a(\zeta)\}$. Since $|1-r\langle\xi,\zeta\rangle|$ differs from $d(\xi,\zeta)^2$ by at most $1-r\leq t^2$, we obtain
\begin{equation}\label{eq:ballcaps}
 B(\zeta,\sqrt{a-1}t)\subseteq E_t(\zeta)\subseteq B(\zeta,\sqrt{a+1}t).
\end{equation}
In the identity $dv=2nr^{2n-1}dr d\sigma(\xi)$ substitute $rdr=-t dt$ and interchange the limits of integration. Recalling that $\delta=t^2$, we obtain
$$
 S^X_{a,W^{1/p}}P[f](\zeta)^2
 =2n\int_0^1\int_{E_t(\zeta)}|W^{1/p}(\zeta)Q_t^Xf(\xi)|^2
 \frac{d\sigma(\xi)}{t^{2n}}\frac{dt}{t}.
$$

For fixed $\xi,t$, the set of vertices $\zeta$ such that $\xi\in E_t(\zeta)$ contains $B(\xi,\sqrt{a-1}t)$ and so has measure at least $c_{n,a}t^{2n}$. Apply the preceding formula to $h\in L^2(\sigma)$ with weight one and integrate first in the vertex. By Tonelli's theorem and \cite[Theorem 1.1(i)]{PWXZ2026} we get
$$
 \int_0^1\|Q_t^X h\|_2^2\frac{dt}{t}
 \lesssim_{n,a}\|S^X_{a,I}P[h]\|_2^2\lesssim_{n,a}\|h\|_2^2.
$$
Having obtained \eqref{eq:energy}, we use the right inclusion in \eqref{eq:ballcaps} at each vertex. As $V(\xi,\sqrt{a+1}t)\asymp_{n,a}t^{2n}$, the result is
$$
 S^X_{a,W^{1/p}}P[f](\zeta)\lesssim_{n,a}S^{\sqrt{a+1}}_{Q^X,W}f(\zeta).
$$

The kernel vanishes outside the range of scales under consideration. In this range $D=t+d(\xi,\eta)\leq1+\sqrt2$ and $V(\xi,D)\asymp_n D^{2n}$. Thus Lemma \ref{lem:ballkernel} gives \eqref{eq:qsize} with $\epsilon=2n$ and the bound for the second term in \eqref{eq:qsmooth} with regularity exponent one. For bounded $f$ we may now apply Theorem \ref{thm:scale} to obtain
$$
 \|S^X_{a,W^{1/p}}P[f]\|_p\lesssim_{n,m,p,a} [W]_{A_p}^{\beta(p)}\|f\|_{p,W}.
$$

Given $f\in L^p(W)$, set $f_j=f\mathbf1_{\{|f|\leq j\}}$. The integral of $|W^{1/p}f|^p$ over the discarded set tends to zero, i.e., $f_j\to f$ in $L^p(W)$ and hence in $L^1$. If $E\subset\mathbb B$ is compact, then
$$
 \sup_{z\in E}|XP[f_j-f](z)|\leq
 \sup_{E\times\mathbb S}|X_zP(z,\eta)|\|f_j-f\|_1\to0.
$$
Using Fatou's lemma on the approach regions and again on the sphere, we obtain the estimates for $R$ and $\bar R$ with $\|f\|_{p,W}$ on the right. The equality $P[1]=1$ allows the substitution of $f-f_0$ for the boundary function.
\end{proof}

At a given vertex, multiplication by the matrix commutes with differentiation in the ball. Accordingly, for an $m\times m$ matrix $M$ let $S^{\rm rad}_{a,M}$ and $S^{\rm inv}_{a,M}$ be defined by replacing $W^{1/p}(\zeta)$ with $M$. Fix $\zeta\in\mathbb S$, $1<b<c<a$. We claim that if $w=P[g]$ with $g\in L^1(\sigma;\mathbb C^m)$, then
\begin{equation}\label{eq:areacomp}
 S^{\rm rad}_{c,M}w(\zeta)\lesssim_n S^{\rm inv}_{c,M}w(\zeta)
 \lesssim_{n,c,a} S^{\rm rad}_{a,M}w(\zeta).
\end{equation}
Near the origin we need the following additional estimate, in which $r_0\in(0,1)$ depends only on $n,b,c$.
\begin{equation}\label{eq:innergrad}
 \sup_{z\in D_b(\zeta),\ |z|<r_0}|\widetilde\nabla(Mw)(z)|_B
 \lesssim_{n,b,c} S^{\rm inv}_{c,M}w(\zeta).
\end{equation}
To prove the first inequality, put $u=Mw=P[Mg]$. By Cauchy--Schwarz, we have $|Ru|^2\leq |z|^2\sum_j|\partial_{z_j}u|^2$. The same estimate holds for $\bar R$ with $\partial_{\bar z_j}$ in place of $\partial_{z_j}$. Substituting in the formula for the invariant gradient, we obtain
$$
 \frac{2\delta^2}{n+1}\big(|Ru|^2+|\bar Ru|^2\big)\leq|\widetilde\nabla u|_B^2.
$$
The integral of this inequality over the approach region with respect to $d\lambda$ gives the first inequality in \eqref{eq:areacomp}. Suppose first that $n\geq2$. We may then apply \cite[Proposition 3.5 and Lemma 3.3]{PWXZ2026} separately to each of the components of $u$. The sum of the squares gives the second bound in \eqref{eq:areacomp} when its right-hand side is finite, and the estimate \eqref{eq:innergrad}.

Let now $n=1$. Then $u$ is harmonic. Set $\rho=(1-1/c)/4$ and $r_0=\rho/2$. For $|z|\leq2\rho$ we have inclusion in $D_c(\zeta)$ since $|1-z\bar\zeta|/\delta\leq(1-2\rho)^{-1}<c$. By subharmonicity of $H_u=|\partial_zu|^2+|\partial_{\bar z}u|^2$, for $|z|\leq r_0$ and $\rho<s<2\rho$ we get, using the bound three for the Poisson kernel at $z/s$,
$$
 H_u(z)\leq 3\int_{\mathbb S}H_u(s\eta)d\sigma(\eta).
$$
Integrating in $2s ds$ and dividing by $3\rho^2$ we get
$$
 \sup_{|z|\leq r_0}H_u(z)\leq\rho^{-2}\int_{\rho<|y|<2\rho}H_u(y)dv(y).
$$
For one complex variable we have $|\widetilde\nabla u|_B^2=\delta^2 H_u$ and $|Ru|^2+|\bar Ru|^2=|z|^2H_u$. The first formula and the inclusion of the annulus in the smaller approach region give $S^{\rm inv}_{c,M}w(\zeta)^2$ as an upper bound for the annular integral. The second formula gives the upper bound $\rho^{-2}S^{\rm rad}_{a,M}w(\zeta)^2$ by using the lower bound on the radius in the annulus. The former proves \eqref{eq:innergrad}. The latter, together with our bound on the supremum, controls the invariant area integral over $|z|<r_0$. Where $|z|\geq r_0$, the inequality $H_u\leq r_0^{-2}(|Ru|^2+|\bar Ru|^2)$ and an enlargement of the aperture suffice. This finishes the proof of \eqref{eq:areacomp}.

\subsubsection{The boundary pairing}

Green's formula gives an estimate for the pairing against a continuous test function. We transfer the Poisson operator to the test function to take the boundary limit without imposing a weighted norm bound on the data. Constants in the estimates below may depend on $n,m,p,[W]_{A_p}$ and on the apertures.

\begin{lemma}\label{lem:ballpair}
For $a>1$ and $f\in L^1(\sigma;\mathbb C^m)$ the following estimate holds for every $h\in C(\mathbb S;\mathbb C^m)$.
$$
 \Big|\int_{\mathbb S}\langle f-f_0,h\rangle d\sigma\Big|
 \lesssim\|S^{\rm rad}_{a,W^{1/p}}P[f]\|_p\|h\|_{p',W^{-1/(p-1)}}.
$$
\end{lemma}

\begin{proof}
We need only consider the case $\|S^{\rm rad}_{a,W^{1/p}}P[f]\|_p<\infty$. Set $u=P[f-f_0]$ and $w=P[h]$. Denote by $\Gamma(u,w)$ the polarization of $|\widetilde\nabla u|_B^2$, choosing the sesquilinear form linear in $u$. Both functions are invariant harmonic, and $u(0)=0$. The product rule in the proof of \cite[Lemma 3.4]{PWXZ2026} shows that the invariant Laplacian of $\langle u,w\rangle$ equals $2\Gamma(u,w)$. Write
$$
 G(s)=\int_s^1(1-t^2)^{n-1}t^{1-2n}dt,\quad 0<s<1.
$$
In \cite[(3.7)]{PWXZ2026} the normalization gives $G/(2n)$ for the Green function with pole at zero and $(n+1)d\lambda$ for the volume element. On passing to a ball of radius $r<1$ one subtracts the boundary value $G(r)/(2n)$. Green's formula, with the term at zero equal to zero, becomes
\begin{equation}\label{eq:ballgreen}
\begin{split}
 &\int_{\mathbb S}\langle u(r\zeta),w(r\zeta)\rangle d\sigma(\zeta)\\
 =&\frac{n+1}{n}\int_{|z|<r}\Gamma(u,w)(z)[G(|z|)-G(r)]d\lambda(z).
\end{split}
\end{equation}

For $1<b<c<a$ put $m_b(z)=\sigma\{\zeta:z\in D_b(\zeta)\}$. By \eqref{eq:ballcaps} with aperture $b$, $m_b(z)\asymp_{n,b}\delta^n$ (see also \cite[(2.3)]{PWXZ2026}). For $v_1=u$ or $v_1=w$ and a constant matrix $M$ we have
\begin{equation}\label{eq:ballgreenarea}
 \int_{D_b(\zeta)}|\widetilde\nabla(Mv_1)|_B^2\frac{G(|z|)}{m_b(z)}d\lambda(z)
 \lesssim S^{\rm inv}_{c,M}v_1(\zeta)^2.
\end{equation}
Let $r_0$ be as in \eqref{eq:innergrad}. For $r_0\leq s<1$, the substitution of one minus the square of the integration variable gives
$$
 G(s)=\frac12\int_0^{1-s^2}x^{n-1}(1-x)^{-n}dx
 \leq\frac{r_0^{-2n}}{2n}(1-s^2)^n.
$$
Thus $G(|z|)/m_b(z)$ is bounded on $|z|\geq r_0$. For $|z|<r_0$, both $\delta$ and $m_b(z)$ are bounded away from zero. It remains to estimate the singularity of the Green function. By Tonelli's theorem, we have
$$
 \int_0^1G(s)s^{2n-1}ds
 =\frac1{2n}\int_0^1t(1-t^2)^{n-1}dt=\frac1{4n^2}.
$$
Hence $G(|z|)$ is integrable with respect to $d\lambda$ near the origin. Combining \eqref{eq:innergrad} on the inner part of the approach region and the bound for the quotient on the remaining part, we obtain \eqref{eq:ballgreenarea}.

On the right-hand side of \eqref{eq:ballgreen}, we insert the identity
$$
 1=\frac1{m_b(z)}\int_{\mathbb S}\mathbf1_{D_b(\zeta)}(z)d\sigma(\zeta).
$$
Fix $\zeta$ such that $W(\zeta)$ is positive definite. The matrices $W^{1/p}(\zeta)$ and $W^{-1/p}(\zeta)$ are independent of $z$. Since $\langle W^{1/p}(\zeta)x,W^{-1/p}(\zeta)y\rangle=\langle x,y\rangle$, they cancel in each term of the sesquilinear form. Thus we have
\begin{align*}
 |\Gamma(u,w)|=&\big|\Gamma(W^{1/p}(\zeta)u,W^{-1/p}(\zeta)w)\big|\\
 \leq&\big|\widetilde\nabla(W^{1/p}(\zeta)u)\big|_B\big|\widetilde\nabla(W^{-1/p}(\zeta)w)\big|_B.
\end{align*}
For $|z|<r$, we have $0\leq G(|z|)-G(r)\leq G(|z|)$. We take absolute values, interchange the integrals by Tonelli's theorem and apply Cauchy--Schwarz on each approach region with respect to $G(|z|)d\lambda(z)/m_b(z)$. Applying \eqref{eq:ballgreenarea} to both factors and then using \eqref{eq:areacomp} and H\"older's inequality on the sphere, we obtain
\begin{align*}
 &\Big|\int_{\mathbb S}\langle u(r\zeta),w(r\zeta)\rangle d\sigma(\zeta)\Big|\\
 \lesssim&\int_{\mathbb S} S^{\rm inv}_{c,W^{1/p}}u S^{\rm inv}_{c,W^{-1/p}}w d\sigma\\
 \lesssim&\|S^{\rm rad}_{a,W^{1/p}}u\|_p\|S^{\rm rad}_{a,W^{-1/p}}w\|_{p'}.
\end{align*}
The first term in this product is $\|S^{\rm rad}_{a,W^{1/p}}P[f]\|_p$ because radial derivatives vanish on constants. As $W^{-1/(p-1)}\in A_{p'}$ by Lemma \ref{lem:directions}, the estimate in Proposition \ref{ball:upper} gives a bound by a constant multiple of $\|h\|_{p',W^{-1/(p-1)}}$ for the other term.

It remains to pass to the limit on the left-hand side. The kernel $P(r\zeta,\eta)$ is positive and symmetric in the two boundary variables, and its integral in either variable is one. Thus the integral of the absolute value is bounded by $\|f-f_0\|_1\|h\|_\infty$. By Fubini's theorem, we have
$$
 \int_{\mathbb S}\langle u(r\zeta),w(r\zeta)\rangle d\sigma(\zeta)
 =\int_{\mathbb S}\langle f-f_0,P_r(P_rh)\rangle d\sigma.
$$
In the formula for $P_rh-h$ consider separately the ball of radius $\varepsilon>0$ around $\zeta$ and the region outside this ball. On the second region we apply Lemma \ref{lem:ballkernel} and find
$$
 |P_rh(\zeta)-h(\zeta)|\leq
 \sup_{d(\eta,\zeta)<\varepsilon}|h(\eta)-h(\zeta)|
 +C_n\varepsilon^{-4n}(1-r^2)^n\|h\|_\infty.
$$
The first summand is uniformly small for small $\varepsilon$ by uniform continuity. Keeping this value fixed, we let $r\to1$, which takes care of the second summand. Hence $\|P_rh-h\|_\infty\to0$. We have the same convergence for the iterated integral since $P_r$ is a contraction in the supremum norm and $\|P_r(P_rh)-h\|_\infty\leq2\|P_rh-h\|_\infty$. Pairing with $f-f_0\in L^1$ completes the proof.
\end{proof}

It remains to obtain convergence in the weighted norm. Since we know that continuous functions are approximated uniformly, the point is to bound the Poisson operators uniformly in the radius. We use the vertical estimate with only one nonzero term.

\begin{lemma}\label{lem:ballapprox}
For every $f\in L^p(W)$ we have
$$
 \sup_{0<r<1}\|P_rf\|_{p,W}\lesssim_{n,m,p} [W]_{A_p}^{\beta(p)}\|f\|_{p,W}
$$
and also $\lim_{r\to1}\|P_rf-f\|_{p,W}=0$.
\end{lemma}

\begin{proof}
Let $0<r<1$. Take $\tau$ dyadic so that $t/2<\tau\leq t=\sqrt{1-r^2}$. We shall apply the abstract result to the family with $Q_\tau=P_r$ and $Q_s=0$ at every other scale. The quadratic estimate follows by integrating the positive kernel in either variable and applying Schur's test,
$$
 \sum_s\|Q_sh\|_2^2=\|P_rh\|_2^2\leq\|h\|_2^2.
$$
Indeed, $\tau+d(\xi,\eta)\leq t+d(\xi,\eta)\leq2(\tau+d(\xi,\eta))$. The first inequality allows us to use each increment admissible at scale $\tau$ in the kernel estimate at scale $t$, while the second shows that the denominators are comparable. By Lemma \ref{lem:ballkernel} and symmetry, \eqref{eq:qsize} and \eqref{eq:qsmooth} hold uniformly in $r$. But our vertical square function is precisely $|W^{1/p}P_rf|$. The asserted estimate therefore follows from Theorem \ref{thm:scale} for bounded data. With $r$ fixed, the kernel is bounded, so the convergence in mean of the truncations of $f$ in Proposition \ref{ball:upper} implies uniform convergence of the Poisson integrals to $P_rf$.

Uniform convergence for continuous $g$ follows from the proof of Lemma \ref{lem:ballpair}. Consequently
$$
 \|P_rg-g\|_{p,W}\leq\big\|\|W^{1/p}\|_{\mathcal B(\mathbb C^m)}\big\|_p\|P_rg-g\|_\infty\to0.
$$
Continuous functions are dense in $L^p(W)$. For, after truncating $f$ we need only use ordinary $L^p$ approximation for the finite regular measure $\|W^{1/p}\|_{\mathcal B(\mathbb C^m)}^p d\sigma$, since the corresponding norm dominates the weighted norm. We have
$$
 \|P_rf-f\|_{p,W}\leq
 (1+C_{n,m,p}[W]_{A_p}^{\beta(p)})\|f-g\|_{p,W}+\|P_rg-g\|_{p,W},
$$
so for a fixed approximation $g$ we let $r$ tend to one and then let the error of approximation tend to zero.
\end{proof}

\subsubsection{Boundary values and holomorphic Hardy spaces}

Subtracting the value of the Poisson integral at the origin amounts to subtracting the mean of the boundary function. This leaves both area integrals unchanged.

\begin{theorem}\label{ball:main}
Fix $a>1$. For $f\in L^1(\sigma;\mathbb C^m)$ the following three assertions are equivalent.
$$
 f\in L^p(W),\quad S^{\rm rad}_{a,W^{1/p}}P[f]\in L^p(\sigma),\quad
 S^{\rm inv}_{a,W^{1/p}}P[f]\in L^p(\sigma).
$$
In this case the following estimates hold.
\begin{equation}\label{ball:equiv}
 \|f-f_0\|_{p,W}\asymp\|S^{\rm rad}_{a,W^{1/p}}P[f]\|_p\asymp\|S^{\rm inv}_{a,W^{1/p}}P[f]\|_p
\end{equation}
and
\begin{equation}\label{ball:full}
 \sup_{0<r<1}\|P_rf\|_{p,W}\asymp\|f\|_{p,W}
 \asymp\|W^{1/p}f_0\|_p+\|S^{\rm rad}_{a,W^{1/p}}P[f]\|_p.
\end{equation}
\end{theorem}

\begin{proof}
Let us start with $S^{\rm rad}_{a,W^{1/p}}P[f]\in L^p(\sigma)$. The density proof in Lemma \ref{lem:ballapprox} works equally well with the dual weight $W^{-1/(p-1)}$ at exponent $p'$. Thus Lemma \ref{lem:ballpair} allows us to pair $f-f_0$ by continuity with all elements of $L^{p'}(W^{-1/(p-1)})$. By weighted duality there is a function $g\in L^p(W)$ satisfying
$$
 \int_{\mathbb S}\langle g,h\rangle d\sigma
 =\int_{\mathbb S}\langle f-f_0,h\rangle d\sigma,
 \quad \forall h\in C(\mathbb S;\mathbb C^m),
$$
with $\|g\|_{p,W}\lesssim\|S^{\rm rad}_{a,W^{1/p}}P[f]\|_p$. We have $g\in L^1$, and hence the coordinate measures of $(g-f+f_0)d\sigma$ are finite. Each annihilates the continuous functions and so vanishes. Therefore $g=f-f_0$ almost everywhere. The constant function $f_0$ is in the weighted space, and we conclude that $f\in L^p(W)$.

We fix $a'>a$. Applying \eqref{eq:areacomp} at each vertex with apertures $a$ and $a'$, we obtain
$$
 S^{\rm rad}_{a,W^{1/p}}P[f]\lesssim S^{\rm inv}_{a,W^{1/p}}P[f]\lesssim S^{\rm rad}_{a',W^{1/p}}P[f].
$$
In particular the first part of the proof applies if the invariant area norm is finite. Conversely, for $f\in L^p(W)$ the norm of the right-hand side is bounded, by Proposition \ref{ball:upper}, by a constant times $\|f-f_0\|_{p,W}$. We have proved the equivalence of all three conditions, together with \eqref{ball:equiv}.

For the first comparison in \eqref{ball:full} we use the uniform estimate and norm convergence in Lemma \ref{lem:ballapprox}. For the mean, H\"older's inequality gives
$$
 |W^{1/p}(\zeta)f_0|\leq
 \Big(\int_{\mathbb S}\|W^{1/p}(\zeta)W^{-1/p}(\eta)\|_{\mathcal B(\mathbb C^m)}^{p'}d\sigma(\eta)\Big)^{1/p'}
 \|f\|_{p,W}.
$$
Taking the $L^p$ norm with respect to $\zeta$ and using \eqref{mw:ap} with the entire sphere $\mathbb S$ as the ball gives $\|W^{1/p}f_0\|_p\leq [W]_{A_p}^{1/p}\|f\|_{p,W}$. This and Proposition \ref{ball:upper} bound the sum in \eqref{ball:full} by a constant multiple of the weighted norm. In the other direction, decompose $f=f_0+(f-f_0)$ and use \eqref{ball:equiv} for the second term.
\end{proof}

To see why neither radial derivative suffices alone, take $0\ne v_0\in\mathbb C^m$. Both $\overline{\zeta_1}v_0$ and $\zeta_1v_0$ have mean zero. Using \cite[Theorem 2.3]{PWXZ2026} and the fact that the Poisson--Szeg\H{o} kernel is real, we find that their extensions are $\overline{z_1}v_0$ and $z_1v_0$, respectively. But these satisfy
$$
 R(\overline{z_1}v_0)=0,\quad\bar R(z_1v_0)=0.
$$
When $F$ is holomorphic, $\bar R F=0$, so only $R$ contributes to the radial area integral.

\Needspace{10\baselineskip}
\begin{corollary}\label{ball:hardy}
Let $a>1$ and let $F:\mathbb B\to\mathbb C^m$ be holomorphic. With the notation
$$
 \|F\|_{H^p(\mathbb B,W;\mathbb C^m)}=\sup_{0<r<1}\|F(r\cdot)\|_{p,W}
$$
we have
$$
 \|F\|_{H^p(\mathbb B,W;\mathbb C^m)}
 \asymp\|W^{1/p}F(0)\|_p+\|S^R_{a,W^{1/p}}F\|_p,
$$
where either side is finite if the other is. The space of boundary values is the closure in $L^p(W)$ of the vector-valued holomorphic polynomials restricted to the sphere.
\end{corollary}

\begin{proof}
Suppose that either side is finite. The first point is to show that the holomorphic function has boundary values in the sense of the classical space $H^1$. Put $C_*=\big\|\|W^{-1/p}\|_{\mathcal B(\mathbb C^m)}\big\|_{p'}$. For each fixed vertex we can take the norm of the inverse matrix outside the area integral, obtaining
$$
 S^R_{a,I}F(\zeta)\leq\|W^{-1/p}(\zeta)\|_{\mathcal B(\mathbb C^m)}S^R_{a,W^{1/p}}F(\zeta).
$$
By H\"older's inequality applied to the dilates and to this last bound we have
$$
 \|F(r\cdot)\|_1\leq C_*\|F(r\cdot)\|_{p,W},\quad
 \|S^R_{a,I}F\|_1\leq C_*\|S^R_{a,W^{1/p}}F\|_p.
$$
If the weighted Hardy norm is finite, the claim follows at once from the first bound. For a finite area norm we use the second bound and apply \cite[Theorem B]{P2016} componentwise to $F-F(0)$ with exponent one and aperture $2a$ in the notation of that paper. Then in either case \cite[Theorem 2.3]{PWXZ2026} gives us a boundary function $f\in L^1(\sigma;\mathbb C^m)$, obtained almost everywhere by radial limits, such that $F=P[f]$.

Let us check that the boundary values have finite weighted norm in either case. Starting with a finite weighted Hardy norm, we obtain this immediately from Fatou's lemma, since
$$
 \|f\|_{p,W}^p\leq\liminf_{r\to1}\|F(r\cdot)\|_{p,W}^p<\infty.
$$
If we start with a finite area integral norm, $f\in L^p(W)$ follows from Theorem \ref{ball:main}. Indeed, the other radial derivative vanishes by holomorphy, so that $\bar RF=0$ and the full radial area integral coincides with the one in the statement. In either case we have $F(0)=f_0$. The two bounds in \eqref{ball:full} now give the asserted comparison.

We prove the assertion about the closure by approximating the dilates. Lemma \ref{lem:ballapprox} gives $F(r\cdot)=P_rf\to f$ in $L^p(W)$ as $r\to1$. For fixed $r<1$ the Taylor polynomials of $z\mapsto F(rz)$ converge uniformly on the closed unit ball, by holomorphy on the larger ball of radius $1/r$. Since $\|W^{1/p}\|_{\mathcal B(\mathbb C^m)}\in L^p(\sigma)$, the convergence on the sphere also holds in the weighted norm. This proves that $f$ belongs to the stated closure.

Conversely, let the boundary restrictions of holomorphic polynomials $f_j$ tend to $f$ in $L^p(W)$ and therefore in $L^1$. Since $P[f_j]=f_j$, on every compact set $E\subset\mathbb B$ we obtain
$$
 \sup_{z\in E}|f_j(z)-P[f](z)|
 \leq\sup_{E\times\mathbb S}P(z,\eta)\|f_j-f\|_1\to0.
$$
Thus $P[f]$ is holomorphic as a locally uniform limit of holomorphic polynomials. By \eqref{ball:full}, its weighted Hardy norm is finite. It follows from Lemma \ref{lem:ballapprox} that its dilates converge in $L^p(W)$ to $f$.
\end{proof}

\

\noindent\textbf{AI statement.} During this research, we used OpenAI's ChatGPT to work through mathematical arguments, organize and draft the manuscript, and edit its \LaTeX{} source. We reviewed its suggestions and revised the arguments and exposition for clarity. We take full responsibility for the accuracy and integrity of the article, including its mathematical arguments and conclusions.

\

\noindent\textbf{Conflict of interest.} On behalf of all authors, the corresponding author states that there is no conflict of interest.

\

\noindent\textbf{Data availability.} No data was used for the research described in the paper.

\

\end{document}